\documentclass{amsart}
\usepackage{amssymb}
\usepackage{tikz}
\usepackage{xcolor}
\definecolor{NotationBlue}{RGB}{0,70,180}

\usepackage{needspace}
\newcommand{\cL}{\mathcal{L}}

\DeclareMathOperator{\tr}{tr}

\newtheorem{theorem}{Theorem}[section]
\newtheorem{lemma}[theorem]{Lemma}
\newtheorem{proposition}[theorem]{Proposition}

 \theoremstyle{definition}

\newtheorem{example}[theorem]{Example}

\theoremstyle{remark}
\newtheorem{remark}[theorem]{Remark}

\numberwithin{equation}{section}

\DeclareMathOperator{\diag}{diag}
\newcommand{\R}{\mathbb R}
\newcommand{\cD}{\mathcal D}
\newcommand{\Ga}[1]{\Gamma_{#1}}
\newcommand{\clGa}[1]{\overline{\Gamma}_{#1}}
\usepackage[bookmarksnumbered,hidelinks,
  pdftitle={The Dirichlet problem for degenerate k-curvature equations with nonhomogeneous boundary data}]{hyperref}

\begin{document}
\raggedbottom

\title[]
{The Dirichlet problem for degenerate $k$-curvature equations with nonhomogeneous boundary data}

\author{Heming Jiao}
\address{School of Mathematics and Institute for Advanced Study in Mathematics, Harbin Institute of Technology,
         Harbin, Heilongjiang 150001, China}
\email{jiao@hit.edu.cn}

\author{Zhizhang Wang}
\address{School of Mathematical Sciences, Fudan University, Shanghai 200433, China}
\email{zzwang@fudan.edu.cn}

\author{Jin Yan}
\address{Institute of Mathematics, Academy of Mathematics and Systems Science, Chinese Academy of Sciences, 55 Zhongguancun East Road, 
         Beijing 100190, China.}
\email{yanjin@amss.ac.cn}

\author{Shiqi Yin}
\address{School of Mathematical Sciences, Fudan University, Shanghai 200433, China}
\email{sqyin25@m.fudan.edu.cn}

\begin{abstract}
We study the Dirichlet problem for degenerate $k$-curvature and $k$-Hessian equations
with nonhomogeneous boundary data. The existence of a unique $C^{1,1}$ admissible solution to the boundary
is proved.
We then prove a conjecture of Ivochkina, Trudinger
and Wang \cite{ITW}.

\end{abstract}

\maketitle
\enlargethispage{3pt}

\section{Introduction}

Let $\Omega$ be a bounded domain in $\R^n$ and $\kappa[M_u]$ the
principal curvatures of the graph $M_u=\{(x,u(x)):x\in\Omega\}$ with
respect to the upward unit normal. We consider the Dirichlet problem
\begin{equation}\label{eq:pde}
 \begin{cases}
 \sigma_k(\kappa[M_u])=f(x,u)\ge0 &\text{in }\Omega,\\
 u=\varphi &\text{on }\partial\Omega,
 \end{cases}
\end{equation}
where $2\le k<n$. Recall that the G{\aa}rding cone and the elementary
symmetric functions are given by
\[
 \Ga k=\{\lambda\in\R^n\mid \sigma_j(\lambda)>0,\ 1\le j\le k\},\qquad
 \sigma_j(\lambda)=\sum_{i_1<\cdots<i_j}\lambda_{i_1}\cdots\lambda_{i_j}.
\]
We call $u\in C^2(\Omega)$ strictly admissible if $\kappa[M_u]\in\Ga k$
in $\Omega$. For the degenerate equation, we call
$u\in C^{1,1}(\overline\Omega)$ admissible if $\kappa[M_u]\in\clGa k$
almost everywhere in $\Omega$. The equation and the subsolution
inequality are understood almost everywhere.
For a symmetric matrix $A=(a_{ij})$ we write $A\in\Ga j$ if
$\lambda(A)\in\Ga j$. We put $\sigma_l(A)=\sigma_l(\lambda(A))$ and
$\sigma_l^{ij}(A)=\partial\sigma_l(A)/\partial a_{ij}$.

The equation \eqref{eq:pde} is closely related to the following $k$-Hessian equation
\begin{equation}\label{eq:hessian}
 \begin{cases}
 \sigma_k(\lambda(D^2u))=f(x)\ge0 &\text{in }\Omega,\\
 u=\varphi &\text{on }\partial\Omega,
 \end{cases}
\end{equation}
where $\lambda(D^2u)$ is the eigenvalue vector of $D^2u$. We call
$u\in C^{1,1}(\overline\Omega)$ $k$-admissible for \eqref{eq:hessian}
if $\lambda(D^2u)\in\clGa k$ almost everywhere in $\Omega$.

For the non-degenerate case, i.e., $f>0$, Caffarelli, Nirenberg and Spruck \cite{CNS3} proved the
classical solvability of \eqref{eq:hessian} for smooth data on uniformly
$(k-1)$-convex domains. Trudinger \cite{TrH} gave another proof of
the boundary estimate for the double normal derivative which applies
also to Hessian quotient equations.

When $f$ is allowed to vanish, the main issue is to establish the
$C^{1,1}$ estimate independently of $\inf_\Omega f$. For $k=n$,
\eqref{eq:hessian} is the Monge-Amp\`ere equation. Caffarelli,
Nirenberg and Spruck \cite{CNSMA} proved the global $C^{1,1}$
regularity for $f\equiv0$. Under the assumption
$f^{1/(n-1)}\in C^{1,1}(\overline\Omega)$, Guan \cite{Guan} obtained
the estimate for $\varphi=0$ and Guan, Trudinger and Wang \cite{GTW}
for general boundary values. An example of Wang \cite{Wang95} shows
that the exponent $1/(n-1)$ is optimal.

For $2\le k<n$, the $C^{1,1}$ estimate for \eqref{eq:hessian} under
the assumption $f^{1/k}\in C^{1,1}(\overline\Omega)$ follows from
the work of Krylov \cite{KrylovB,KrylovH}. Ivochkina, Trudinger and
Wang \cite{ITW} gave a different proof. Q.~Wang and Xu \cite{WX}
obtained $C^{1,1}$ solvability under a weaker condition which gives
an upper bound for $|D(f^{1/k})|$ and a lower bound for $D^2(f^{1/k})$
where $f>0$. For degenerate equations involving linear combinations
of $\sigma_j(D^2u)$, we refer to Guan and Zhang \cite{GZ}.

Motivated by \cite{GTW}, Ivochkina, Trudinger and Wang
\cite[Section~4.2]{ITW} asked whether the assumption
$f^{1/k}\in C^{1,1}(\overline\Omega)$ can be replaced by
\[
                   f^{1/(k-1)}\in C^{1,1}(\overline\Omega).
\]
They pointed out that Wang's example can be modified to show the
optimality of the exponent $1/(k-1)$. For any $\epsilon>0$, Dinew,
Pli\'s and Zhang \cite[Proposition~1.3]{DPZ} constructed an example
in the unit ball for which $f^{1/(k-1)+\epsilon}\in C^{1,1}$ while
the solution fails to be $C^{1,1}$.

For $\varphi=0$, Dong \cite{Dong} obtained the $C^{1,1}$ estimate
assuming that $f^{1/(k-1)}$ is semiconvex and
$|D(f^{1/(k-1)})|^2\le C f^{1/(k-1)}$. For general boundary values,
Jiao and Wang \cite[Theorems~1.1 and~1.2]{JW24} proved the boundary
and global second order estimates for convex solutions on uniformly
convex domains under the assumption $f^{1/(k-1)}\in C^{1,1}(\overline\Omega)$.
Note that for $k<n$, a $k$-admissible solution need not be convex.
Lyu \cite[Theorem~1.3(i)]{Lyu25} proved solvability assuming in addition
that $f^{1/(k-1)}$ has a nonnegative $C^{1,1}$ extension to a
neighborhood of $\overline\Omega$ and that $\Delta u$ satisfies a
lower bound near boundary points where $\Delta u$ is large.
More recently, Lyu \cite[Theorem~1.2]{Lyu26}
settled the case $k=2$ on strictly mean convex domains. We shall
return to \eqref{eq:hessian} in Theorem~\ref{thm:hessian}.

Let us review results on the equation \eqref{eq:pde}. For $f>0$,
the Dirichlet problem with homogeneous boundary values was studied
by Caffarelli, Nirenberg and Spruck \cite{CNS} for a general class
of curvature equations and by Ivochkina \cite{Ivo90} for the
$k$-curvature equation. For general boundary values, Ivochkina
\cite{Ivo91} established solvability under suitable geometric
conditions. See also Trudinger \cite{TrC}.
For curvature quotient equations, Lin and Trudinger \cite{LT}
considered constant boundary values and Ivochkina, Lin and Trudinger
\cite{ILT} extended their result to general boundary values.

Degenerate curvature equations arise naturally in the Weyl problem
for metrics of nonnegative Gauss curvature studied by Guan and Li
\cite{GLW} and Hong and Zuily \cite{HZ}, and in the prescribed Gauss
curvature measure problem studied by Guan and Li \cite{GLA}.
For graphs, the case $k=n$ corresponds to the prescribed Gauss
curvature equation. In the presence of barriers, the estimates of
Guan \cite{Guan} and Guan, Trudinger and Wang \cite[Section~6]{GTW}
apply also to this equation.

Urbas \cite{Urbas} derived an interior curvature bound in terms of
the $L^p$ norm of the mean curvature for $p>kn/2$. Sheng, Urbas and
Wang \cite{SUW} obtained an estimate of Pogorelov type for affine
boundary values. Assuming the existence of a $(k+1)$-convex upper
function, H.~Jiao and Y.~Jiao \cite{JJ} obtained such an estimate for \eqref{eq:pde}
independently of $\inf f$. As an application, they proved the
existence of an admissible solution in
$C^{1,1}_{\rm loc}(\Omega)\cap C^0(\overline\Omega)$ for affine
boundary values in the presence of a subsolution.

For $\varphi=0$, Jiao and Wang \cite[Theorem~1.2]{JW22} proved global
$C^{1,1}$ solvability of \eqref{eq:pde} on uniformly $k$-convex
$C^{2,1}$ domains provided $f\ge0$, $f_u\ge0$,
$f^{1/(k-1)}\in C^{1,1}(\R^n\times\R)$ and there exists an
admissible $C^{1,1}$ subsolution.

In this paper we consider nonhomogeneous boundary values and assume
\begin{equation}\label{eq:root}
             \tilde f:=f^{1/(k-1)}\in C^{1,1}(\overline\Omega\times\R).
\end{equation}
For $\varphi=0$, \eqref{eq:root} suffices for the second order estimate
in \cite[Theorem~1.6]{JW22} once $|Du|$ is bounded. We dispense with
the nonnegative $C^{1,1}$ extension of $\tilde f$ used in \cite{JW22}
to estimate the gradient.

Let $d$ be the distance to $\partial\Omega$ in $\Omega$,
$\nu_\Omega=Dd$ the unit interior normal and
$K=(\sigma_{\alpha\beta})=-D^2d|_{T\partial\Omega}$ the second
fundamental form of $\partial\Omega$. We call $\Omega$ uniformly
$j$-convex if $\kappa^b=\lambda(K)$ lies in a compact subset of $\Ga j$.

Let $D_T$ denote tangential differentiation on $\partial\Omega$. Put
\[
 Y=D_T\varphi,\qquad \gamma(p)=(I+pp^t)^{-1/2},\qquad
 K_\varphi=\gamma(Y)K\gamma(Y).
\]
We assume that there exists a positive constant $\theta_b$ such that
\begin{equation}\label{eq:cone}
             K_\varphi-\theta_b I\in\Ga{k-1}\quad\text{on }\partial\Omega.
\end{equation}

Our main result is the following theorem.

\begin{theorem}\label{thm:main}
Suppose $\Omega$ is a bounded domain in $\R^n$ with $\partial\Omega\in
C^{3,1}$ and $\varphi\in C^{3,1}(\partial\Omega)$ satisfies \eqref{eq:cone}.
Suppose $f\ge0$, $f_u\ge0$ and \eqref{eq:root} holds. Assume further
that there exists an admissible function $\underline u\in C^{1,1}(\overline\Omega)$
satisfying
\begin{equation}\label{eq:sub}
 \begin{cases}
 \sigma_k(\kappa[M_{\underline u}])\ge f(x,\underline u)&\text{in }\Omega,\\
 \underline u=\varphi&\text{on }\partial\Omega .
 \end{cases}
\end{equation}
Then there exists a unique admissible solution $u\in C^{1,1}(\overline\Omega)$
of \eqref{eq:pde}. Moreover,
\begin{equation}\label{eq:existbound}
 \underline u\le u\le\max_{\partial\Omega}\varphi,\qquad
 \|u\|_{C^{1,1}(\overline\Omega)}\le C,
\end{equation}
where $C$ depends only on $n,k,\theta_b$, the $C^{3,1}$ geometry of
$\partial\Omega$, $\|\varphi\|_{C^{3,1}(\partial\Omega)}$,
$\|\underline u\|_{C^{0,1}(\overline\Omega)}$ and
$\|{\tilde f}\|_{C^{1,1}(\overline\Omega\times[-\mu-2,\mu+2])}$,
with $\mu=\|\underline u\|_{C^0(\overline\Omega)}$.
\end{theorem}

If $\Omega$ is uniformly $k$-convex, \eqref{eq:cone} holds for arbitrary
boundary values by Proposition~\ref{prop:cone}. For general $\varphi$,
however, uniform $(k-1)$-convexity alone does not suffice for the second
order estimate, even if $f$ is bounded away from zero. See
Example~\ref{ex:boundary}.

Since $\underline u$ enters the bound in \eqref{eq:existbound} only
through its Lipschitz norm, it is natural to ask whether a Lipschitz strict
subsolution in the viscosity sense suffices as in \cite[Remark~1.5]{JW22}.

The proof of Theorem~\ref{thm:main} relies on the a priori $C^{1,1}$
estimate independent of $\inf f$. For the gradient estimate, $D_xf^{1/k}$
may be unbounded under \eqref{eq:root}. By using $(u-\varphi)/d$ in the
auxiliary function near $\partial\Omega$, we need only the estimate
$d|D_xf|\le Cf^{1-1/k}$ there.

Once the gradient is bounded, by \cite[Theorem~4.1]{JW22} it suffices
to estimate the second order derivatives on $\partial\Omega$. The
major difficulty lies in estimating the double normal derivative.
Let $u$ be a smooth solution with $\kappa[M_u]\in\Ga k$ on
$\overline\Omega$. At a boundary point write the second fundamental
form of $M_u$ as $h=\left(\begin{smallmatrix}h'&\mathbf h\\ \mathbf h^t&c\end{smallmatrix}\right)$
in an orthonormal frame with the last vector the unit conormal to
$\partial M_u$. When $\varphi=0$, $h'$ is a scalar multiple of $K$.
For general $\varphi$, the two terms $\gamma(Y)\Phi\gamma(Y)$ and
$u_{\nu_\Omega}K_\varphi$ in \eqref{eq:bdblocks} may nearly cancel
even if $|u_{\nu_\Omega}|$ is bounded away from zero. Here
$\Phi=\nabla^2_{\partial\Omega}\varphi$. By \eqref{eq:pde} and
\eqref{eq:apborder} we have
\begin{equation}\label{eq:introenergy}
 c=\frac{f-\sigma_k(h')}{\sigma_{k-1}(h')}
       +\frac{\mathbf{h}^t(\sigma_{k-1}^{ij}(h'))\mathbf{h}}{\sigma_{k-1}(h')} .
\end{equation}
Adapting the proof of \cite[Lemma~5.1]{JW24} for the $k$-Hessian
equation, we first obtain
$f+|\sigma_k(h')|\le C\sigma_{k-1}(h')$ on $\partial M_u$.
For the second term, the usual estimate for the mixed derivatives
is insufficient since $\sigma_{k-1}(h')$ may be arbitrarily small.
For $k=2$ this term is $|\mathbf h|^2/\tr h'$. For $k\ge3$ the
eigenvalues of $(\sigma_{k-1}^{ij}(h'))$ may be of different orders
and $h'$ need not be positive semidefinite.

Suppose $\Lambda=1+\max_{\overline\Omega}\sigma_1(\kappa[M_u])$
tends to infinity along a sequence of solutions. Then at some boundary
point the second term in \eqref{eq:introenergy} is at least
$c_0\Lambda$ for some $c_0>0$. We first estimate the pure tangential
derivatives near the boundary. By a change of variables we then
obtain a limiting equation. Using the uniqueness of its solution
and a barrier argument, we prove that the second term in
\eqref{eq:introenergy} is $o(\Lambda)$, a contradiction.

The argument for the double normal derivative also applies to
\eqref{eq:hessian} and gives an affirmative answer to the question
of Ivochkina, Trudinger and Wang \cite[Section~4.2]{ITW}.

\begin{theorem}\label{thm:hessian}
Suppose $2\le k<n$ and $\Omega$ is a bounded uniformly $(k-1)$-convex
domain in $\R^n$ with $\partial\Omega\in C^{3,1}$. Suppose
$\varphi\in C^{3,1}(\partial\Omega)$, $f\ge0$ and
$f^{1/(k-1)}\in C^{1,1}(\overline\Omega)$. Then \eqref{eq:hessian}
has a unique $k$-admissible solution $u\in C^{1,1}(\overline\Omega)$
satisfying
\[
                 \|u\|_{C^{1,1}(\overline\Omega)}\le C,
\]
where $C$ depends only on $n,k,\Omega$,
$\|\varphi\|_{C^{3,1}(\partial\Omega)}$ and
$\|f^{1/(k-1)}\|_{C^{1,1}(\overline\Omega)}$ and is independent of
$\inf_\Omega f$.
\end{theorem}

By \cite[Sections~2 and~3]{JW24} it suffices to estimate $D^2u$ on
$\partial\Omega$ for smooth admissible solutions of \eqref{eq:hessian}
with $f>0$. In Sections~\ref{sec:operator}--\ref{sec:high} take
$h=D^2u$, $H=\Delta u$ and $L=\sigma_k^{ij}(h)\partial_{ij}$.
Put $b=u_{\nu_\Omega}$. Since $h'=\Phi-bK$ and $D_Tb=\mathbf h-KY$
on $\partial\Omega$, \eqref{eq:geometric} holds with $l=P:K$ and
$Z=P:(\nabla_T\Phi-b\nabla_T K)+lKY$. Extend $\Phi,K$ along the normals
and put $\mathcal R=P:(\Phi-bK)$. Since $Lu_i=f_i$ and the frame in
\eqref{eq:movingframe} depends only on $Dd$, applying \eqref{eq:apcodazzi}
to the third order terms gives \eqref{eq:collardiff} for $U=Q-\mathcal R$
without the term $-CHR_E$.

In Section~\ref{sec:scales} take $x_0$ as the origin and the interior
normal as the $t$-axis in $\R^n$. Subtracting $u(0)+Du(0)\cdot x$
from $u$ and $\varphi$ leaves $D^2u$ unchanged. Now
$B=D_Y^2\varphi(0)$ and $Z=D_Y(P:D_Y^2\varphi)(0)$, so \eqref{eq:jets}
follows from \eqref{eq:bdgap}. The rescaling \eqref{eq:flat} gives
the same limiting equation. Thus \eqref{eq:highgoal} gives the desired
bound by \eqref{eq:energy} with $v_0=1$. We conclude as in
Section~\ref{sec:existence} with $Z_\epsilon=Du_\epsilon$, using
\cite[Theorem~3.4]{Wang} for $f>0$.

After some preliminaries in Section~\ref{sec:prelim}, we establish
the gradient estimate in Section~\ref{sec:gradient}.
Sections~\ref{sec:operator}--\ref{sec:scales} are devoted to the
tangential and mixed derivatives. We study the limiting equation in
Section~\ref{sec:scalar}, estimate the double normal derivative in
Section~\ref{sec:high} and prove Theorem~\ref{thm:main} in
Section~\ref{sec:existence}. We give an example in Section~\ref{sec:example}.
The algebraic inequalities and the uniqueness result used in the
proof are given in the appendices.

\section{Preliminaries}\label{sec:prelim}

We follow the notation of \cite[Section~2]{JW22}. Denote by $D$
and $D^2$ the Euclidean gradient and Hessian, respectively, and by
$\{\epsilon_1,\ldots,\epsilon_{n+1}\}$ the standard basis of $\R^{n+1}$.
We write $u_i=D_i u$, $u_{ij}=D_{ij}u$ and sum over repeated indices
unless otherwise indicated. Put $m=k-1$ and $N=n-1$.
For nonnegative quantities $A$ and $B$, we write $A\asymp B$ if
$C^{-1}B\le A\le CB$ for some constant $C\ge1$.

Let $M=M_u$ be the graph of $x_{n+1}=u(x)$ and $X=(x,u(x))$ its
position vector. The upward unit normal to $M$ is given by
\[
 \nu=\frac{(-Du,1)}w,\qquad w=\sqrt{1+|Du|^2},\qquad
 v=\langle\nu,\epsilon_{n+1}\rangle=\frac1w.
\]
In the coordinate frame $\{X_i\}$ the metric and second fundamental
form of $M$ are given by $\delta_{ij}+u_i u_j$ and $u_{ij}/w$,
respectively. Set $p=Du$, $r=D^2u$ and
\[
 \gamma=\gamma(p)=(I+pp^t)^{-1/2}=I-\frac{pp^t}{w(1+w)}.
\]
In the orthonormal frame $e_i=\gamma_{ij}X_j$ we have, as in
\cite[(2.1)--(2.3)]{JW22},
\begin{equation}\label{eq:shape}
 h=A[u]=v\gamma r\gamma,\qquad G(r,p)=\sigma_k(v\gamma r\gamma).
\end{equation}
Thus the equation in \eqref{eq:pde} takes the form $G[u]:=G(D^2u,Du)=f(x,u)$.

Let $\nabla$ be the Levi-Civita connection on $M$ and $R_{ijst}$ the
components of its curvature tensor in a local orthonormal frame
$\{e_1,\ldots,e_n\}$. The Gauss and Weingarten formulas and the
Codazzi and Gauss equations read
\begin{equation}\label{eq:gaussgraph}
 \begin{aligned}
  \nabla_{ij}X&=h_{ij}\nu, & \nabla_i\nu&=-h_{ij}e_j,\\
  \nabla_l h_{ij}&=\nabla_j h_{il}, & R_{ijst}&=h_{is}h_{jt}-h_{it}h_{js}.
 \end{aligned}
\end{equation}
In particular,
\begin{equation}\label{eq:graphheight}
 |\nabla u|^2=1-v^2,\qquad \nabla_{ij}u=vh_{ij},\qquad
 \nabla_i v=-h_{ij}\nabla_j u .
\end{equation}

Write $\kappa=\kappa[M]$, $\sigma_j=\sigma_j(\kappa)$, $H=\sigma_1=\tr h$ and
\[
 \sigma_k^{ij}=\frac{\partial\sigma_k}{\partial h_{ij}},\qquad
 \sigma_k^{ij,pq}=\frac{\partial^2\sigma_k}{\partial h_{ij}\partial h_{pq}}.
\]
For a set $I$ of indices, let $\sigma_{j;I}(\lambda)$ denote
$\sigma_j(\lambda)$ with $\lambda_i$ set equal to zero for $i\in I$.
Put $\sigma_0=1$ and $\sigma_j=0$ for $j<0$. In a principal frame
$(\sigma_k^{ij})$ is diagonal with entries $\sigma_{k-1;i}(\kappa)$.
For a strictly admissible solution $u$ of \eqref{eq:pde}, we have
\begin{equation}\label{eq:graphtrace}
 \sum_i\sigma_k^{ii}=(n-k+1)\sigma_{k-1},\qquad
 \sigma_k^{ij}h_{ij}=kf,\qquad \sigma_k^{ij}\nabla_{ij}u=kvf .
\end{equation}
More generally, for $\psi\in C^2(\R^{n+1})$, by \eqref{eq:gaussgraph},
\begin{equation}\label{eq:graphrestriction}
 \sigma_k^{ij}\nabla_{ij}\psi
 =\sigma_k^{ij}D^2\psi(e_i,e_j)+kf\langle D\psi,\nu\rangle .
\end{equation}
Here and below a function of $x$ is extended independently of $x_{n+1}$.
Differentiating the Weingarten formula and using Codazzi, we obtain
\begin{equation}\label{eq:ambientnormal}
 \sigma_k^{ij}\nabla_{ij}\nu=-R\nu-\nabla f,\qquad
 R=\sigma_k^{ij}h_{il}h_{jl},
\end{equation}
where the derivatives of $\nu$ are taken componentwise.
For $u\in C^4(\Omega)$, contracting the Ricci identity
\cite[(2.5)]{JW22} with $\sigma_k^{ij}$ in a principal frame and using
\eqref{eq:graphtrace}, we obtain
\begin{equation}\label{eq:ricci}
 \sigma_k^{ij}\nabla_{ij}h_{st}
 =\sigma_k^{ij}\nabla_{st}h_{ij}+kf(h^2)_{st}-Rh_{st}.
\end{equation}

Let $G^{ij}=\partial G/\partial r_{ij}$ and $G^i=\partial G/\partial p_i$.
By direct calculation and differentiation of the equation, we have
\begin{equation}\label{eq:lin}
 \begin{gathered}
 (G^{ij})=v\gamma(\sigma_k^{ij})\gamma,\qquad
 G^i=-v^2(kGp_i+2G^{ij}r_{jl}p_l),\\
 Lu_l=f_{x_l}+f_u u_l,\qquad L=G^{ij}\partial_{ij}+G^i\partial_i .
 \end{gathered}
\end{equation}
It follows from \eqref{eq:shape} that
\begin{equation}\label{eq:pull}
 (G^{ij})r=\gamma(\sigma_k^{ij})A[u]\gamma^{-1},\qquad
 r(G^{ij})r=v^{-1}\gamma^{-1}A[u](\sigma_k^{ij})A[u]\gamma^{-1}.
\end{equation}
Write $\langle\xi,\eta\rangle_{\sigma_k}=\sigma_k^{ij}\xi_i\eta_j$.
For $\psi=\psi(x)$, by \eqref{eq:graphrestriction} and \eqref{eq:lin},
\[
 v\sigma_k^{ij}\nabla_{ij}\psi=G^{ij}\psi_{ij}-kv^2f u_i\psi_i.
\]
Since $D_i\log v=-v^2u_{il}u_l$, we obtain
\begin{equation}\label{eq:graphlinear}
 \cL\psi:=\sigma_k^{ij}\nabla_{ij}\psi
       +2\langle\nabla\log v,\nabla\psi\rangle_{\sigma_k}
       =v^{-1}L\psi .
\end{equation}

For symmetric matrices $A,B$ we write $A:B=\tr(AB)$, $A\geq B$ if
$A-B$ is positive semidefinite and $A\le_m B$ if $B-A\in\clGa m$.
As in \cite[Section~2]{JW24}, we also write $S_l[A]=\sigma_l(A)$
and $S_l^{ij}[A]=\sigma_l^{ij}(A)$. Let
\[
 \Gamma_j^*=\{P\mid P:A\ge0\ \text{for all } A\in\Ga j\},\qquad
 \mathcal P_m=\{P\in\Gamma_m^*\mid\tr P=1\}.
\]
Clearly $P\geq 0$ for $P\in\Gamma_j^*$. We put $|\xi|_P^2=\xi^tP\xi$.

For a symmetric tensor $W$, denote by $W'$ its restriction to a
hyperplane and by $\lambda'(W')$ the eigenvalues of $W'$. If
$h\in\Ga k$, then $h'\in\Ga m$
since $\sigma_j(h')=\sigma_{j+1}^{nn}(h)>0$ for $1\le j\le m$ in a
frame with $e_n$ normal to the hyperplane. Writing
$h=\left(\begin{smallmatrix}h'&\mathbf h\\ \mathbf h^t&c_h\end{smallmatrix}\right)$
and expanding the principal minors along the last row and column, we have
\begin{equation}\label{eq:apborder}
 \sigma_k(h)=c_h\sigma_m(h')+\sigma_k(h')
                 -\mathbf h^t(\sigma_m^{\alpha\beta}(h'))\mathbf h .
\end{equation}

In orthogonal coordinates $(y,t)$ in $\R^n$ put $p=(p_y,p_t)$ and
$\omega^2=1+|p_y|^2$. To have $e_\alpha$, $1\le\alpha\le N$, tangent
to the graph over $t=\mathrm{constant}$, we take
$e_i=\widehat\gamma_{ij}X_j$, where
\begin{equation}\label{eq:frame}
 \widehat\gamma=\begin{pmatrix}
 \gamma(p_y)&0\\
 -(v/\omega)p_t p_y^t&v\omega
 \end{pmatrix},\qquad h=v\widehat\gamma r\widehat\gamma^t .
\end{equation}
Indeed, $\widehat\gamma(I+pp^t)\widehat\gamma^t=I$. In this frame
\[
 (G^{ij})=v\widehat\gamma^t(\sigma_k^{ij})\widehat\gamma,\qquad
 (G^{ij})r=\widehat\gamma^t(\sigma_k^{ij})h\widehat\gamma^{-t}.
\]
Only $h_{nn}$ depends on $u_{tt}$. By \eqref{eq:apborder}, the coefficient
of $u_{tt}$ in $G$ is $v^3\omega^2\sigma_m(h')$. This agrees with
\cite[(2.16)]{ILT} after multiplication by $v^k$.

For $\delta>0$ small put $\Omega_\delta=\{x\in\Omega\mid d(x)<\delta\}$.
On the level surfaces of $d$ let
\[
 \nu_\Omega=Dd,\qquad \Pi=I-\nu_\Omega\nu_\Omega^t,\qquad
 D_T=\Pi D,\qquad K_d=-D^2d|_{\nu_\Omega^\perp}.
\]
Let $\mathcal I$ be the vector-valued second fundamental form of
$\partial M$ in $\R^{n+1}$ and $\mu$ the interior unit conormal of
$\partial M$ in $M$. Differentiating $u=\varphi$ twice along
$\partial\Omega$ gives $(D^2u)'=\Phi-u_{\nu_\Omega}K$, where
$\Phi=\nabla^2_{\partial\Omega}\varphi$. Taking the $t$-axis in the
direction $\nu_\Omega$ at the point in question, we have $e_n=\mu$ and
by \eqref{eq:frame},
\begin{equation}\label{eq:bdblocks}
 h'=\langle\mathcal I,\nu\rangle=v(C_*-u_{\nu_\Omega}K_\varphi),\qquad
 C_*=\gamma(Y)\Phi\gamma(Y),\quad Y=D_T\varphi .
\end{equation}

\begin{proposition}\label{prop:cone}
Let $\partial\Omega\in C^2$ and $\varphi\in C^1(\partial\Omega)$.
For constant $\varphi$, \eqref{eq:cone} is equivalent to uniform
$(k-1)$-convexity of $\Omega$. If $\Omega$ is uniformly $k$-convex,
\eqref{eq:cone} holds for arbitrary $\varphi$.

Under \eqref{eq:cone}, at each $y\in\partial\Omega$ we have
\[
 \theta_b\le P:K_\varphi(y)\le\|K\|_{C^0}\qquad(P\in\mathcal P_m).
\]
Moreover, in any orthonormal frame of $T_y\partial\Omega$,
\[
 \gamma(p)B\gamma(p)-\tfrac12\theta_b I\in\Ga m
 \quad\text{if}\quad |B-K(y)|+|p-D_T\varphi(y)|\le\delta_0,
\]
where $B$ is symmetric and $\delta_0>0$ depends only on $n$, $\theta_b$,
$\|K\|_{C^0}$ and $\|D_T\varphi\|_{C^0}$.
\end{proposition}

\begin{proof}
The first assertion is clear. If $K-\theta I\in\Ga k$ for some $\theta>0$,
by Ivochkina \cite[Lemma~3.1]{Ivo91} (see also Jiao and Wang
\cite[Proposition~2.1]{JW22}) we have
$K_\varphi-\theta\gamma(Y)^2\in\Ga m$. Thus we may take
$\theta_b=\theta/(1+\|D_T\varphi\|_{C^0}^2)$.
The bounds for $P:K_\varphi$ follow from \eqref{eq:cone}, $P\geq 0$
and $\tr P=1$. Finally, for $\delta_0$ small,
$\gamma(p)B\gamma(p)\geq K_\varphi(y)-\tfrac12\theta_b I$,
which proves the last assertion by \eqref{eq:cone}.
\end{proof}

In particular, under \eqref{eq:cone}, for any $C^2$ extension of $\varphi$,
$\gamma(D_T\varphi)K_d\gamma(D_T\varphi)-\tfrac12\theta_b I\in\Ga m$
near $\partial\Omega$, since $K_d$ and $D_T\varphi$ vary by $O(d)$
along the normals.

We finally recall some inequalities. By \eqref{eq:lin} and
\eqref{eq:graphtrace},
\begin{equation}\label{eq:gtrace}
 (n-k+1)v^3\sigma_{k-1}\le\sum_iG^{ii}\le(n-k+1)v\sigma_{k-1}.
\end{equation}
By the Newton--Maclaurin inequalities, cf.\ \cite[(2.6)--(2.7)]{JW22},
\begin{equation}\label{eq:newton}
 \sigma_{k-1}\ge cH^{1/m}{\tilde f}^{m-1},\qquad
 \sigma_{k-1}\ge c f^{m/k}.
\end{equation}
Thus for bounded $f$ we have $f\le C\sigma_{k-1}$ and
\begin{equation}\label{eq:decay}
 (\tilde f^{m-1}+f)/\sigma_{k-1}\le CH^{-1/m}\qquad\text{if }H\ge1.
\end{equation}

Suppose $f\ge0$ and \eqref{eq:root} holds. For $|u|\le M_0$, we have
$|Df|\le C\tilde f^{m-1}$, where $Df=(D_xf,f_u)$ and $C$ depends on
$\|\tilde f\|_{C^{1,1}(\overline\Omega\times[-M_0-1,M_0+1])}$. As in \cite[(5.8)]{JW22}, applying
\cite[Lemma~3.1]{Blocki} to $\tilde f(\cdot,z)$ with $z=u(x)$ fixed
and using \eqref{eq:newton}, we get
\begin{equation}\label{eq:gradsource}
 d|D_x f^{1/k}|\le C,\qquad d|D_x f|\le Cf^{1-1/k}\le C\sigma_{k-1}.
\end{equation}
If $Z$ is a unit vector tangent to the cylinder over a level surface
of $d$ in $\overline\Omega_\delta$, applying the same lemma to the
restriction of $\tilde f$ to the cylinder in local coordinates gives
\begin{equation}\label{eq:leafsource}
 |D_Z\tilde f|\le C\sqrt{\tilde f},\qquad
 |D_Z f|\le C\tilde f^{m-1/2}\le C\sigma_{k-1}.
\end{equation}
The constants in \eqref{eq:gradsource} and \eqref{eq:leafsource} are
independent of $\inf f$ and the gradient of $u$.

\section{The gradient estimate}\label{sec:gradient}

In this section we give the global gradient estimate for \eqref{eq:pde}.

\begin{theorem}\label{thm:gradient}
Suppose $\partial\Omega\in C^2$, $\varphi\in C^2(\partial\Omega)$,
$f\ge0$, $f_u\ge0$ and \eqref{eq:root}, \eqref{eq:cone} hold.
Let $u\in C^3(\Omega)\cap C^1(\overline\Omega)$ be a strictly
admissible solution of \eqref{eq:pde}. Suppose there exists
$\underline u\in C^{0,1}(\overline\Omega)$ such that $\underline u\le u$
in $\Omega$ and $\underline u=\varphi$ on $\partial\Omega$. Then
\begin{equation}\label{eq:grad}
                    \max_{\overline\Omega}|Du|\le C,
\end{equation}
where $C$ depends only on $n,k,\theta_b,\Omega$,
$\|\varphi\|_{C^2(\partial\Omega)}$, $\|\underline u\|_{C^{0,1}(\overline\Omega)}$
and the $C^{1,1}$ norm of $\tilde f$ on $\overline\Omega\times[-\mu-1,\mu+1]$,
where $\mu=\|\underline u\|_{C^0(\overline\Omega)}$.
\end{theorem}

One may take the subsolution in Theorem~\ref{thm:main} as $\underline u$
by applying Lemma~\ref{lem:strict} to $\underline u-\epsilon$ and $u$
in $\{d>\delta\}$ and letting first $\delta$ and then $\epsilon$ tend to zero.

In the following two lemmas we assume the hypotheses of
Theorem~\ref{thm:gradient}. Extend $\varphi$ to $\overline\Omega$ with
controlled $C^2$ norm and choose $\rho\in C^2(\overline\Omega)$ depending
only on $\Omega$ such that $cd\le\rho\le\min\{d,1\}$ in $\Omega$ and
$\rho=d$ near $\partial\Omega$. Put
\[
                         q=\frac{u-\varphi}{\rho}.
\]

\begin{lemma}\label{lem:qbound}
We have
\begin{equation}\label{eq:quotientbound}
               \sup_\Omega |q|+\max_{\partial\Omega}|Du|\le C.
\end{equation}
\end{lemma}

\begin{proof}
By assumption and the maximum principle,
$\underline u\le u\le\max_{\partial\Omega}\varphi$. Since
$\underline u=\varphi$ on $\partial\Omega$, we have $u-\varphi\ge-Cd$.
It remains to prove $u-\varphi\le Cd$ near $\partial\Omega$.
By Proposition~\ref{prop:cone}, for $\delta>0$ small,
$\tr(\gamma(D_T\varphi)K_d\gamma(D_T\varphi))\ge N\theta_b/2$ in
$\{0<d\le\delta\}$. Choose $J$ large so that $u\le\varphi+Jd$ on
$\{d=\delta\}$. At a positive interior maximum of $u-\varphi-Jd$ in
this strip, the trace of $h$ on the graph over the level surface of $d$ is at most
\[
 v\tr\{\gamma(D_T\varphi)(D^2\varphi|_{\nu_\Omega^\perp}-JK_d)\gamma(D_T\varphi)\}<0
\]
for large $J$, contrary to $h\in\Ga k\subset\Ga2$. Thus $|q|\le C$.
Since $\rho=d$ near $\partial\Omega$, $q$ extends continuously to
$\partial\Omega$ with $q=u_{\nu_\Omega}-\varphi_{\nu_\Omega}$ there.
This proves \eqref{eq:quotientbound}.
\end{proof}

\begin{lemma}\label{lem:qderivatives}
In $\Omega$ we have
\[
 \rho|\nabla q|\le C,\qquad
 \rho^2|\sigma_k^{ij}\nabla_{ij}q|\le C\sigma_{k-1}.
\]
Moreover, at any point where $w$ is sufficiently large, choosing
$e_1$ such that $\nabla_1u=|\nabla u|$, we have $\rho\nabla_1q\ge1/2$.
\end{lemma}

\begin{proof}
Differentiating $\rho q=u-\varphi$, we have
\[
 \rho\nabla q=\nabla u-\nabla\varphi-q\nabla\rho.
\]
The first estimate follows from \eqref{eq:quotientbound} and $|\nabla u|\le1$.
Differentiating once more and using \eqref{eq:graphtrace}, we get
\[
 \rho\sigma_k^{ij}\nabla_{ij}q
 =\frac{kf}{w}-\sigma_k^{ij}
    \big(\nabla_{ij}\varphi+q\nabla_{ij}\rho+2\nabla_iq\,\nabla_j\rho\big).
\]
By \eqref{eq:graphtrace}, \eqref{eq:graphrestriction} and $f\le C\sigma_{k-1}$,
the absolute value of the right hand side is bounded by
$C(1+|\nabla q|)\sigma_{k-1}\le C\sigma_{k-1}/\rho$.

Finally, if $\nabla_1u=|\nabla u|$, then $(\nabla_1u)^2=1-1/w^2$
by \eqref{eq:graphheight}. Hence the horizontal projection of $e_1$
has length $1/w$ and
\[
 \rho\nabla_1q=\nabla_1u-\nabla_1\varphi-q\nabla_1\rho
              \ge\nabla_1u-C/w\ge1/2
\]
for $w$ sufficiently large.
\end{proof}

\begin{proof}[Proof of Theorem~\ref{thm:gradient}]
We consider the test function
\[
\phi=\log w+Bq,
\]
where $B>0$ is to be chosen later. By Lemma~\ref{lem:qbound}, it suffices
to bound $w$ at an interior maximum $x_0$ of $\phi$. Suppose $w(x_0)$
is sufficiently large.
Choose an orthonormal frame on $M$ with $\nabla_1u=|\nabla u|$ and
$\nabla_i u=0$ for $i\ge2$ at $X_0=(x_0,u(x_0))$.
By \eqref{eq:graphheight}, $\nabla_i w=w^2h_{il}\nabla_l u$. Thus at $X_0$,
\begin{equation}\label{eq:negative}
              \nabla_i\phi=wh_{i1}\nabla_1u+B\nabla_iq=0.
\end{equation}
By Lemma~\ref{lem:qderivatives}, $\rho\nabla_1q\ge1/2$. Hence
$h_{11}<0$ by \eqref{eq:negative} with $i=1$.
Taking the second derivatives of $\phi$ at $X_0$, we get
\[
 \nabla_{ij}\phi=w^2h_{i1}h_{j1}(\nabla_1u)^2
 +w\nabla_jh_{i1}\nabla_1u+wh_{il}\nabla_{jl}u+B\nabla_{ij}q.
\]
Contracting with $\sigma_k^{ij}$ and using
\eqref{eq:gaussgraph} and \eqref{eq:graphheight}, we obtain
\begin{equation}\label{eq:jacobi}
 \begin{aligned}
 0&\ge w^2\sigma_k^{ij}h_{i1}h_{j1}(\nabla_1u)^2
       +w\langle\nabla u,\nabla f\rangle+\sigma_k^{ij}h_{il}h_{jl}+B\sigma_k^{ij}\nabla_{ij}q\\
  &\ge B^2\sigma_{k-1}(\nabla_1q)^2+w\langle\nabla u,\nabla f\rangle+B\sigma_k^{ij}\nabla_{ij}q.
 \end{aligned}
\end{equation}
Indeed, write $e_1=\sum_i a_i\tau_i$ in a principal frame $\{\tau_i\}$.
Since $h_{11}=\sum_i a_i^2\kappa_i<0$ and $\sigma_{k-1;i}\ge\sigma_{k-1}$
for $\kappa_i<0$, we have by the Cauchy--Schwarz inequality
\[
 \sigma_k^{ij}h_{i1}h_{j1}
 =\sum_i\sigma_{k-1;i}\kappa_i^2a_i^2
 \ge\sigma_{k-1}\sum_{\kappa_i<0}\kappa_i^2a_i^2
 \ge\sigma_{k-1}h_{11}^2.
\]
The last inequality in \eqref{eq:jacobi} now follows from \eqref{eq:negative} with $i=1$.

Since $f_u\ge0$ and $\rho\le d$, by \eqref{eq:gradsource} we have
\[
 w\langle\nabla u,\nabla f\rangle
 =\frac1w\sum_j u_j(f_{x_j}+f_u u_j)\ge-|D_xf|\ge-C\sigma_{k-1}/\rho.
\]
It follows from \eqref{eq:jacobi}, Lemma~\ref{lem:qderivatives} and $\rho\le1$ that
\[
          0\ge\left(\frac{B^2}{4}-CB-C\right)\frac{\sigma_{k-1}}{\rho^2},
\]
a contradiction for $B$ sufficiently large. This proves \eqref{eq:grad}.
\end{proof}

\begin{remark}\label{rem:nonmonotone}
The following example shows that the assumption $f_u\ge0$ in
Theorem~\ref{thm:gradient} cannot be dropped in general, even when $f$
is uniformly positive. A similar example for the prescribed mean
curvature equation was given by Bergner \cite{Bergner}.

For $0<\delta\le1/2$, define $u=A(t-1)$ in $B_{\sqrt2}$ by
$|x|^2=P(t)=1+(1-\delta)t^3+\delta t$, $-1\le t\le1$.
Then $u=0$ on $\partial B_{\sqrt2}$ and $|Du|=2A/\delta$ on $\{|x|=1\}$.
Since $2-P(t)=(1-t)\{(1-\delta)(1+t+t^2)+\delta\}\ge3(1-t)/4$,
the function $\underline u=-4A(2-|x|^2)/3$ is a common lower bound
with zero boundary value.
Let $W^2=(P')^2+4A^2P$. By direct calculation, the principal
curvatures in the tangential and radial directions are respectively
\[
 \lambda=2A/W,\qquad
 \mu=\lambda\frac{(P')^2-2PP''}{W^2}\ge-3\lambda/A^2 .
\]
Taking $A>0$ with $A^2>3k/(n-k)$, we see that $u$ is admissible.
Let $f_\delta(z)=\binom{n-1}{k-1}\lambda^{k-1}
(\mu+(n-k)\lambda/k)$ with $t=1+z/A$.
Since $W>0$ even for $\delta=0$, $f_\delta$ is uniformly positive
with uniformly bounded derivatives on $[-2A,0]$. Extending $f_\delta$
by a smooth cutoff to a positive constant outside a slightly larger
interval, we obtain \eqref{eq:root} uniformly in $\delta$. However,
$\max|Du|\to\infty$ as $\delta\to0$.
\end{remark}

\section{Estimates for the mixed tangential-normal derivatives}\label{sec:operator}\label{sec:collar}

In Sections~\ref{sec:operator}--\ref{sec:high} let $u$ satisfy the hypotheses of
Theorem~\ref{thm:second}. Thus $u$ is smooth, $\kappa[M_u]\in\Ga k$ on
$\overline\Omega$ and $\|u\|_{C^1(\overline\Omega)}\le L$. Constants $C$ depend
only on the data in that theorem. In particular,
$\sum_iG^{ii}\asymp\sigma_{k-1}$ by \eqref{eq:gtrace}.
By \cite[Theorem~4.1]{JW22},
\begin{equation}\label{eq:maximum}
 \max_{\overline\Omega}|D^2u|\le C(1+\max_{\partial\Omega}|D^2u|),
 \qquad
 \max_{\overline\Omega}H\le C(1+\max_{\partial\Omega}H).
\end{equation}
Indeed, \eqref{eq:root} implies the semiconvexity condition there and the
argument at an interior maximum is independent of the boundary values.
Also $|D^2u|\asymp |h|\asymp H$ by the gradient bound and $\kappa[M_u]\in\Ga2$.

For the tangential and mixed derivatives we follow \cite[Section 3]{JW22}.
We indicate the changes needed for $u=\varphi$ and \eqref{eq:cone}.
The tangential estimate follows at once from
$(D^2u)'=\Phi-u_{\nu_\Omega}K$ on $\partial\Omega$.

Extend $\varphi$ to a $C^{3,1}$ function in $\overline\Omega_\delta$.
Set $X_a=\Pi\epsilon_a$, $1\le a\le n$, and
\[
 q_a=X_a(u-\varphi),\qquad E_\varphi=\sum_a q_a^2,\qquad
 \mathcal E_T=\tr(\Pi r(G^{ij}) r).
\]
Thus $q_a=0$ on $\partial\Omega$. We retain the quadratic term in the
calculation of \cite[(3.12)--(3.16)]{JW22} for use in Section~\ref{sec:parallel}.

\begin{lemma}\label{lem:energy}
In $\Omega_\delta$ we have
\[
 |Lq_a|\le C\sigma_{k-1}+C\sqrt{\sigma_{k-1}\mathcal E_T},\qquad
 LE_\varphi\ge c\mathcal E_T-C\sigma_{k-1} .
\]
If $E$ is the tangent space to the graph over a level surface of $d$, then
$\cL E_\varphi\ge c\tr_E(h(\sigma_k^{ij})h)-C\sigma_{k-1}$.
\end{lemma}
\begin{proof}
For $X=X_a$ we have
\[
 Lq_a=D_{(X,Xu)}f+2G^{ij}(\partial_iX^l)u_{lj}+u_l LX^l-L(X\varphi).
\]
By Lemma~\ref{lem:drift} and \eqref{eq:lin},
$|(G^{ij})r|+|(G^i)|\le C(f+\sqrt{\sigma_{k-1}\mathcal E_T})$.
This and \eqref{eq:leafsource} give the first inequality. Since
$(\partial_i q_a)_{ai}=\Pi r+O(1)$, the second follows by the product
rule and Young's inequality. The last assertion follows from
\eqref{eq:graphlinear} and $\mathcal E_T\asymp\tr_E(h(\sigma_k^{ij})h)$
by \eqref{eq:pull} and Lemma~\ref{lem:drift}.
\end{proof}

The barrier in \cite[(3.7)--(3.10)]{JW22} uses uniform $k$-convexity.
Under \eqref{eq:cone} we use the following construction. Let
\[
 \Lambda=1+\max_{\bar\Omega}H,\qquad
 P_0=G^{ij}\partial_{ij}-kv^2f Du\cdot D .
\]

\begin{lemma}\label{lem:etabarrier}
Given $L>0$, take $a$ sufficiently large, then $b$ large and
$\delta>0$ small. In $\bar\Omega_\delta$ the function
$\underline u=\varphi-ad+bd^2$ satisfies
\[
          A[\underline u]\in\Ga k,\qquad
          \sigma_k(A[\underline u])>L .
\]
The choices here depend only on $n,k,L,\theta_b$, the geometry of
$\partial\Omega$ and $\|\varphi\|_{C^2}$. If also
$a>2(\|Du\|_\infty+\|D\varphi\|_\infty+1)$, there exists $\eta$ with
\begin{equation}\label{eq:etabarrier}
 cd\le\eta\le Cd,\quad D_{\nu_\Omega}\eta\ge c,\quad |D\eta|\le C,\quad
 -P_0\eta\ge c\sigma_{k-1}-Cf .
\end{equation}
\end{lemma}

\begin{proof}
Put $Y=D_T\varphi$. For $2bd\le1$, the tangential block in \eqref{eq:frame} is
\[
 v_{\underline u}\gamma(Y)\{D^2\varphi|_{\nu_\Omega^\perp}+(a-2bd)K_d\}\gamma(Y) .
\]
By Proposition~\ref{prop:cone}, this lies uniformly in $\Ga m$ for large $a$.
The mixed entries are $O_a(1)$ and the last entry is
$2bv_{\underline u}^3(1+|Y|^2)+O_a(1)$. Expanding in this entry proves the
first assertion for large $b$.

With the additional restriction on $a$, $z=u-\underline u$ satisfies $z\asymp d$ and $c\le D_{\nu_\Omega}z\le |Dz|\le C$.
Put $S=D^2\underline u$, $\zeta=Dz$. Since the two graph metrics agree on
$\zeta^\perp$, the restriction of $v\gamma S\gamma$ to $(\gamma\zeta)^\perp$
is orthogonally equivalent to a restriction of $(v/v_{\underline u})A[\underline u]$,
hence lies uniformly in $\Ga m$. Expanding in the direction $\gamma\zeta$
and using duality gives, for $\lambda$ large and $c>0$ small,
\[
 v\gamma(S+\lambda \zeta\zeta^t)\gamma-cI\in\Ga k,\qquad
G^{ij}S_{ij}+\lambda G^{ij}\zeta_i\zeta_j\ge c\sigma_{k-1}.
\]
Taking $\eta=1-e^{-\lambda z}$, we obtain
\[
 P_0\eta=\lambda e^{-\lambda z}
 (kf-G^{ij}S_{ij}-\lambda G^{ij}\zeta_i\zeta_j-kv^2fp\cdot \zeta)\le-c'\sigma_{k-1}+Cf .
\]
This proves \eqref{eq:etabarrier}.
\end{proof}

\begin{theorem}\label{prop:mixedbound}
We have the estimates
\begin{equation}\label{eq:mixedbound}
 |D_T(u-\varphi)|\le Cd\quad\text{in }\Omega_\delta,\qquad
 |D^2u(X,\nu_\Omega)|+|D_Tu_{\nu_\Omega}|\le C\quad\text{on }\partial\Omega
\end{equation}
for any unit tangential vector $X$ on $\partial\Omega$. Suppose
$\chi\in C^{1,1}$ satisfies $\chi\ge u_{\nu_\Omega}$ on $\partial\Omega$ near
$x_0$ and $\chi(x_0)=u_{\nu_\Omega}(x_0)$. Then $u_{\nu_\Omega\nu_\Omega}(x_0)\le C$, where
$C$ also depends on the neighborhood and $\|\chi\|_{C^{1,1}}$.
Moreover, if $x\in\Omega_\delta$, $y\in\partial\Omega$ and $y_x$ is
the nearest boundary point to $x$, then
\begin{equation}\label{eq:modulus}
 |Du(x)-Du(y)|\le C(\sqrt{d(x)}+|y_x-y|).
\end{equation}
\end{theorem}

\begin{proof}
Following \cite[Lemma 3.3 and (3.27)]{JW22}, we first show that $W\le0$
on $\partial\Omega$ implies $W\le Cd$ in $\Omega_\delta$ for either of the functions
\[
\begin{aligned}
 W_0&=\pm q_a+E_\varphi,\\
 W_1&=|Du-p_*|^2+\xi\cdot(Du-p_*)-\ell\cdot(x-x_0)-A|x-x_0|^2,
\end{aligned}
\]
where $x_0\in\partial\Omega$, $p_*=Du(x_0)$ and $\xi,\ell\in\R^n$, $A>0$ are bounded constants.

Put $\mathcal E=\mathcal E_T$ for $W_0$ and $\mathcal E=\tr(r(G^{ij})r)$
for $W_1$. By Lemma~\ref{lem:energy} for $W_0$, and by \eqref{eq:lin}
and $|Df|\le C{\tilde f}^{m-1}$ for $W_1$, we have
\[
 LW\ge c\mathcal E-C(\sigma_{k-1}+{\tilde f}^{m-1}).
\]
Indeed, the quadratic term in $W_1$ gives $2\mathcal E$ and
$|(G^i)|\le C(f+\sqrt{\sigma_{k-1}\mathcal E})$.
By Lemma~\ref{lem:drift} and $\mathcal E_T\le\mathcal E$,
\[
 |(P_0-L)W|\le C f|DW|+C\sqrt{\mathcal E\,G^{ij}W_iW_j}.
\]
Thus for $b$ large, $\widetilde W=e^{bW}-1$ satisfies
\begin{equation}\label{eq:Wmixed}
 P_0\widetilde W\ge-C(\sigma_{k-1}+{\tilde f}^{m-1}+f|D\widetilde W|),
 \qquad |D\widetilde W|\le C(1+H).
\end{equation}
For $K_1$ large, $\widetilde W-K_1\eta\le0$ on $\partial\Omega_\delta$.
At a positive interior maximum we have $|D\widetilde W|=K_1|D\eta|\asymp K_1$,
so $H\ge cK_1-C$. By \eqref{eq:etabarrier}, \eqref{eq:Wmixed} and \eqref{eq:decay},
\[
 0\ge P_0(\widetilde W-K_1\eta)\ge(cK_1-C)\sigma_{k-1}-CK_1f-C{\tilde f}^{m-1}>0,
\]
a contradiction. Hence $bW\le\widetilde W\le K_1\eta\le Cd$.

Taking both signs in $W_0$ gives $|q_a|\le Cd$, hence \eqref{eq:mixedbound}
by differentiation at the boundary. In particular $Du$ is uniformly
Lipschitz on $\partial\Omega$. Thus $W_1\le0$ there for $\xi=\ell=0$ and
$A$ large. Taking $x_0=y_x$ gives \eqref{eq:modulus}.

Finally, suppose $\chi$ touches $u_{\nu_\Omega}$ from above at $x_0$.
Take $\xi=\nu_\Omega(x_0)$ and $\ell=D_T(\chi-\nu_\Omega\cdot p_*)(x_0)$.
On $\partial\Omega$ near $x_0$,
\[
 \xi\cdot(Du-p_*)=u_{\nu_\Omega}-\nu_\Omega\cdot p_*+O(|x-x_0|^2)
 \le\ell\cdot(x-x_0)+C|x-x_0|^2.
\]
Increasing $A$ gives $W_1\le0$ on all of $\partial\Omega$. Since $W_1(x_0)=0$,
we obtain $u_{\nu_\Omega\nu_\Omega}(x_0)=D_{\nu_\Omega}W_1(x_0)\le C$.
\end{proof}

By \eqref{eq:mixedbound} and Proposition~\ref{prop:cone},
$\gamma(D_Tu)K_d\gamma(D_Tu)-\tfrac12\theta_b I\in\Ga m$
near $\partial\Omega$. Hence for small $\beta>0$,
\begin{equation}\label{eq:distancebar}
 G^{ij}(d^2-\beta d)_{ij}\ge c\sigma_{k-1}\qquad(0\le d\le\beta/4).
\end{equation}
In fact, applying \eqref{eq:frame} to $\diag((\beta-2d)K_d,2)$, we
obtain the tangential block $(\beta-2d)v\gamma(D_Tu)K_d\gamma(D_Tu)$,
mixed entries of order $O(\beta)$ and last diagonal entry
$2v^3(1+|D_Tu|^2)+O(\beta)$. Expanding as in the proof of
Lemma~\ref{lem:etabarrier} gives \eqref{eq:distancebar}.

We now use the notation of \eqref{eq:bdblocks}. By \eqref{eq:frame} and
\eqref{eq:mixedbound} we have $h'\in\Ga m$, $|h'|+|\mathbf h|\le C$ and
$c_h=v^3(1+|Y|^2)u_{\nu_\Omega\nu_\Omega}+O(1)$.
For $P\in\mathcal P_m$ put $Q_b=P:h'$ and
\[
 Z_\alpha=\langle P:\nabla^\perp_\alpha\mathcal I,\nu\rangle,\qquad
 l=\langle P:\mathcal I,\mu\rangle .
\]
Here $\nabla^\perp\mathcal I$ uses the induced tangent and normal
connections on $\partial M_u$. With $P$ parallel at the given point,
the Weingarten equation gives
\begin{equation}\label{eq:geometric}
                 \nabla_E Q_b=Z-l\mathbf{h} ,
\end{equation}
where $\nabla_E$ denotes the gradient on $\partial M_u$.

\begin{lemma}\label{lem:bdmom}
On $\partial M_u$, with $p=\sigma_m(h')$ and $S=(\sigma_m^{ij}(h'))$, we have
\begin{align}
 f+|\sigma_{m+1}(h')|+\tr(S(h')^2)&\le Cp ,\label{eq:bdmom}\\
 \tr(P(h')^2)+|Z|_P^2&\le C Q_b,\qquad
 |\nabla_E Q_b|_P^2\le C\Lambda Q_b .\label{eq:bdgap}
\end{align}
\end{lemma}

\begin{proof}
We adapt the argument of Jiao and Wang \cite[Lemma 5.1]{JW24} to construct
an upper support for $u_{\nu_\Omega}$.
Fix $y\in\partial M_u$. Extend $P$ with constant entries in a local
orthonormal frame parallel at $y$ and of bounded $C^{1,1}$ norm.
Thus $|\nabla_E P(x)|\le C|x-y|$. By \eqref{eq:bdblocks} and
Proposition~\ref{prop:cone},
\[
 w_P=\frac{P:C_*}{P:K_\varphi}-u_{\nu_\Omega}=\frac{Q_b}{v(P:K_\varphi)}\asymp Q_b .
\]
Suppose $w_P(y)$ is small. The minimum of $w_P(x)+|x-y|^2$ in a fixed
boundary chart is attained at an interior point $z$ with
$w_P(z)+|z-y|^2\le w_P(y)$ and $|\nabla_E w_P(z)|\le C\sqrt{w_P(y)}$.
Thus $u_{\nu_\Omega}$ has a $C^{1,1}$ upper support at $z$ with bounded norm,
obtained by subtracting this minimum from $(P:C_*)/(P:K_\varphi)+|x-y|^2$.
By Theorem~\ref{prop:mixedbound}, $c_h(z)\le C$. Expanding the
equation and using Newton's identity we get at $z$
\[
 f+\mathbf{h}^tS\mathbf{h}+\frac{\tr(S(h')^2)}{m+1}
 =\left(c_h+\frac{\tr h'}{m+1}\right)p\le Cp .
\]
Since $P\leq Q_b S/p$ by Lemma~\ref{lem:block}, we have
$|\mathbf{h}|_P^2+\tr(P(h')^2)\le Cw_P(y)$ at $z$. Also
$|\nabla_E Q_b(z)|\le C\sqrt{w_P(y)}$, since $v(P:K_\varphi)$ is uniformly
Lipschitz on the boundary by \eqref{eq:mixedbound}. The extra term
$(\nabla_E P):h'$ in \eqref{eq:geometric} at $z$ is $O(|z-y|)$.
It follows that $|Z(z)|_P^2\le Cw_P(y)$. Both $h'$ and $Z$ are uniformly
Lipschitz, so the first inequality in \eqref{eq:bdgap} follows at $y$.
It is immediate when $w_P(y)$ is bounded away from zero.
The second follows from \eqref{eq:geometric} and
$\mathbf{h}^tP\mathbf{h}\le H Q_b$ by Lemma~\ref{lem:block}.

Taking $P=S(y)/\tr S(y)$ gives $\tr(S(h')^2)\le Cp$ and hence
$|\sigma_{m+1}(h')|\le Cp$. Put $F=\sigma_m^{1/m}$ and
$t=\tr DF(h'(y))\ge F(I)$. Then $F(h'(y))=tQ_b(y)$ and by concavity
$F(h'(z))\le tQ_b(z)\le C F(h'(y))$ when $w_P(y)$ is small.
By \eqref{eq:leafsource}, $\sqrt{\tilde f}$ is Lipschitz on the boundary
graph. Since $f(z)\le Cp(z)$,
\[
 {\tilde f}(y)\le C\{{\tilde f}(z)+|z-y|^2\}\le C\{F(h'(z))+w_P(y)\}\le C F(h'(y)).
\]
For $w_P(y)$ bounded below, $F(h'(y))$ is bounded below as well.
This proves \eqref{eq:bdmom}.
\end{proof}

\section{Estimates for the pure tangential derivatives near the boundary}\label{sec:parallel}

We compare the tangential part of $h$ on the level surfaces of $d$
with the second fundamental form of the fixed boundary graph. Let
\[
\begin{gathered}
 a=(Dd,0),\quad s=a\cdot \nu,\quad w_d=\sqrt{1-s^2},\\
 \mu=(a-s\nu)/w_d,\quad\lambda=s/w_d,\quad E=TM\cap a^\perp .
\end{gathered}
\]
Thus $E$ is the tangent space to the graph over a level surface of $d$
and $\mu$ is its unit normal in $M$. Choosing $e_n=\mu$, we write
\[
\begin{gathered}
 h=\begin{pmatrix}C&\mathbf{h}\\ \mathbf{h}^t&c\end{pmatrix},\quad
 \mathcal M=h(\sigma_k^{ij})h,\quad R=\tr\mathcal M,\\
 R_E=\tr\mathcal M_{EE},\quad Q=P:C,\quad P\in\mathcal P_m .
\end{gathered}
\]
Note that $C=h'$ on $\partial M_u$ in the notation of
\eqref{eq:bdblocks}. Let $p=\sigma_m(C)$ and $S=(\sigma_m^{ij}(C))$.
By Lemma~\ref{lem:block}, $P\leq QS/p$. Combining this with
$\tr(SC^2)+(m+1)\mathbf{h}^tS\mathbf{h}=p(\tr C+(m+1)c)-(m+1)f$, we get
\begin{equation}\label{eq:compression}
 \tr(PC^2)+\mathbf{h}^tP\mathbf{h}\le CHQ .
\end{equation}

Extend $\mathcal I$ to an ambient bilinear form by projecting both
arguments onto the tangent plane of $\partial M_u$ at
$(y_x,\varphi(y_x))$, where $y_x$ is the nearest boundary point to $x$.
This extension is $C^{1,1}$ and independent of the height.
Extending $d$ independently of the last coordinate, put
\begin{equation}\label{eq:reference}
 \Xi=P:\mathcal I|_E,\qquad \mathcal R=\langle\Xi,\nu\rangle,\qquad
 U=(Q-\mathcal R)/v .
\end{equation}
Then $U=0$ on $\partial\Omega$ by \eqref{eq:bdblocks}. We prove

\begin{theorem}\label{prop:collar}
There exist positive constants $d_0$ and $C$ such that
\begin{equation}\label{eq:collar}
 Q-\mathcal R\le C\Lambda d\quad\text{in }\Omega_{d_0}
 \quad\text{for all }P\in\mathcal P_m .
\end{equation}
\end{theorem}

In the proof of Theorem~\ref{prop:collar} we use $\cL$ in
\eqref{eq:graphlinear} and write $\cL_0=\sigma_k^{ij}\nabla_{ij}$.
Fix a point $x_0$ on the graph over $\Omega_\delta$. Let the columns of
$e^0$ be an orthonormal basis of $E(x_0)$ and let $\Pi_E(x)$ denote
the orthogonal projection onto $E(x)$. We extend $P$ with constant
entries in the orthonormal frame
\begin{equation}\label{eq:movingframe}
 e(x)=\Pi_E(x)e^0\big((e^0)^t\Pi_E(x)e^0\big)^{-1/2}.
\end{equation}

\begin{lemma}\label{lem:collardiff}
At $x_0$ we have
\begin{equation}\label{eq:collardiff}
 \cL U\ge c\cD_P-CHR_E-C(1+H)\sigma_{k-1}-C{\tilde f}^{m-1},
\end{equation}
where $\cD_P=P^{\alpha\beta}\cD_h(\nabla_\alpha h,\nabla_\beta h)$
and $\cD_h$ is the polarization of
$-\sigma_k^{ij,pq}W_{ij}W_{pq}+m(\sigma_k^{ij}W_{ij})^2/(kf)$.
For $C^{3,1}$ data the inequality holds at points of twice
differentiability of $\mathcal I$ and ${\tilde f}|_M$.
\end{lemma}

\begin{proof}
We choose geodesic coordinates at $x_0$ in the directions
$e_\alpha,\mu$. Since $\Pi_E^2=\Pi_E$ and $(e^0)^te(x)$ is symmetric, at
$x_0$ we have $\Omega_i=e^t D_i e=0$ and
$\partial_i\Omega_j+\partial_j\Omega_i=0$. For convenience, let
\[
\begin{gathered}
 \xi_i=D^2d(e_i,\nu),\quad (D_0)_{i\alpha}=D^2d(e_i,e_\alpha)/w_d,\\
 h_E=(h_{i\alpha}),\quad h_\mu=h\mu,\quad
 q=\lambda h_E+D_0,\quad K_1=(\mathcal M\mu)_E .
\end{gathered}
\]
Differentiating $s=a\cdot \nu$ and $e_\alpha\cdot a=0$, we obtain
\[
 \nabla s=\xi-w_d h_\mu,\quad D_i e_\alpha=h_{i\alpha}\nu-q_{i\alpha}\mu,
 \quad D^2d(e_i,\mu)=-\lambda \xi_i .
\]
Let $X_d=\nabla d=w_d\mu$. Since $\nabla X_d=D^2d|_{TM}+sh$, by Codazzi
\[
 \cL_0X_d=2h(\sigma_k^{ij})\xi-w_d\mathcal M\mu+s\nabla f+O(\sigma_{k-1}).
\]
Indeed, differentiating $D^2d|_{TM}$ gives $h(\sigma_k^{ij})\xi+kf\xi+O(\sigma_{k-1})$
after contraction. Projecting the identity for $\cL_0(w_d\mu)$ onto $E$,
using $\nabla_i\mu=q_{i\alpha}e_\alpha$, $\nabla w_d=-\lambda\nabla s$
and $|f_E|=|\nabla_E f|\le C\sigma_{k-1}$ by \eqref{eq:leafsource}, we get
\[
 \beta:=-(\cL_0\mu)_E=(1+2\lambda^2)K_1+V_0,\qquad
 |V_0|\le C(\sigma_{k-1}+\sqrt{\sigma_{k-1} R}).
\]
Here $\cL_0$ acts on tangent fields by covariant differentiation.
For the ambient derivatives of the frame, differentiate its inner
products with $e_\gamma,\mu,\nu$ twice. Using \eqref{eq:movingframe}
and \eqref{eq:ambientnormal}, we obtain
\[
 \cL_0^{\rm amb}e_\alpha
 =-\mathcal M_{i\alpha}e_i-(q^t(\sigma_k^{ij})q)_{\gamma\alpha}e_\gamma
    +\beta_\alpha\mu+\{f_\alpha-2(q^t(\sigma_k^{ij})h_\mu)_\alpha\}\nu .
\]
Put $\mathcal B=HR_E+(1+H)\sigma_{k-1}$. By the product rule,
\[
 |D\Xi|_{\sigma_k}^2\le C(R_E+\sigma_{k-1}),\qquad
 |\cL_0^{\rm amb}\Xi|\le C\mathcal B,\qquad
 |\cL_0\mathcal R+R\mathcal R|\le C(\mathcal B+{\tilde f}^{m-1}).
\]
In fact $\tr(q^t(\sigma_k^{ij})q)\le C(R_E+\sigma_{k-1})$, the derivatives of the extended
tensor are bounded and
$\sqrt{R(R_E+\sigma_{k-1})}\le C\mathcal B$ since $R\le (n-k+1)H^2\sigma_{k-1}$.
The last estimate follows by differentiating $\langle\Xi,\nu\rangle$
and using $|\nabla f|\le C{\tilde f}^{m-1}$.

Next we estimate $\cL_0 Q$. Let $W_\alpha=\nabla_\alpha h$.
Differentiating $\sigma_k(h)=f$ twice and using \eqref{eq:ricci}
and the above formulas for the frame, we obtain
\begin{align*}
 \cL_0Q={}&P:\nabla^2_M f|_E
      -P^{\alpha\beta}\sigma_k^{ij,pq}(W_\alpha)_{ij}(W_\beta)_{pq}
      +kf\tr(P(h^2)_{EE})-QR\\
   &+2\mathbf{h}^tP\beta+2\{c\tr(Pq^t(\sigma_k^{ij})q)-\tr(PCq^t(\sigma_k^{ij})q)\}
      -4P^{\alpha\beta}q_{j\alpha}\sigma_k^{ij}(W_\beta)_{\mu i}.
\end{align*}
By Lemma~\ref{lem:budgets} applied to $\lambda h_E$ and $D_0$, the
last term is bounded in absolute value by
$C\sqrt{H(R_E+\sigma_{k-1})\cD_P}+C(1+H)|f_E|$. The two terms containing
$q^t(\sigma_k^{ij})q$ are bounded by $CH(R_E+\sigma_{k-1})$. Let $R_P=\tr(P\mathcal M_{EE})$.
By the same lemma, $\mathbf{h}^tPK_1\ge-CH R_P$ and
$(\mathbf{h}^tP\mathbf{h})\mathcal M_{\mu\mu}\le CH^2R_P$. Hence
\[
 |\mathbf{h}^tPV_0|\le CH(\sigma_{k-1}+\sqrt{\sigma_{k-1} R_E})
    +C\sqrt{(\mathbf{h}^tP\mathbf{h})\sigma_{k-1}\mathcal M_{\mu\mu}}\le CH(R_E+\sigma_{k-1}).
\]
By Young's inequality the second line of $\cL_0Q$ is bounded below
by $-\cD_P/2-C\mathcal B$.

Since $f={\tilde f}^m$, we have
\[
 P:\nabla^2_M f|_E-\frac{m}{kf}|f_E|_P^2
 =m{\tilde f}^{m-1}P:\nabla^2_M {\tilde f}|_E
   -\frac{m}{m+1}{\tilde f}^{m-2}|{\tilde f}_E|_P^2\ge-C(1+H){\tilde f}^{m-1}
\]
by \eqref{eq:leafsource} and the Gauss formula, using second differences
along geodesics for ${\tilde f}\in C^{1,1}$. By \eqref{eq:newton},
$(1+H){\tilde f}^{m-1}\le C({\tilde f}^{m-1}+H\sigma_{k-1})$, considering $H\le1$ and $H>1$.
Combining these estimates and using $|U|\le C(1+H)$ in
\[
 v\cL U=\cL_0(Q-\mathcal R)-U\cL_0v,\qquad
 \cL_0v=-vR-\langle\nabla u,\nabla f\rangle,
\]
we see that the terms containing $R$ cancel. This proves
\eqref{eq:collardiff}.
\end{proof}

\begin{proof}[Proof of Theorem~\ref{prop:collar}]
Identify the frame of $E$ with a boundary frame at $y_x$ by orthogonal
projection and normalization. By \eqref{eq:mixedbound} the two frames
differ by $O(d)$, while $|\nu-\nu_b|\le C\Lambda d$ since $|D^2u|\le C\Lambda$.
Here the subscript $b$ denotes the boundary value. Hence
\begin{equation}\label{eq:transport}
 |\mathcal R-Q_b|\le C\Lambda d,\qquad
 \nabla_E\mathcal R=Z_b-\langle\Xi,\mu\rangle \mathbf{h}+O(\Lambda d)
                    \quad(H\le C).
\end{equation}
The first bound holds in the whole collar. For the second we assume
$H\le C$. In differentiating $\Xi$ with \eqref{eq:movingframe}, the
frame derivatives are perpendicular to $E$ and bounded when $H\le C$.
Their projections onto the boundary tangent plane are $O(d)$.
The derivative of $\mathcal I$ contracted with $P$ and $\nu$ gives
$Z_b+O(\Lambda d)$ by the definition of the normal connection. In the term
$\langle\Xi,\nabla_E\nu\rangle$ we use $|\Xi_E|=O(d)$.

We now construct a barrier. By \eqref{eq:distancebar},
$\sigma_k^{ij}D^2d(e_i,e_j)\le C\sigma_k^{nn}-c\sigma_{k-1}$. Let $T_k(h)=fI-h(\sigma_k^{ij})$ and $z=\nabla u$.
We have
\[
 \cL d=\sigma_k^{ij}D^2d(e_i,e_j)+(k+2)sf
                +(2w_d/v)\langle T_k(h)\mu,z\rangle .
\]
By Lemma~\ref{lem:budgets} the last term is bounded by
$C\sqrt{\sigma_k^{nn}R_E}$. For $b_j=d-jd^2$, $j$ sufficiently large
and $jd\le\epsilon<1/4$, we thus get
\[
 \cL b_j=(1-2jd)\cL d-2jw_d^2\sigma_k^{nn}
       \le -c\sigma_{k-1}+Cf+C R_E/j .
\]
Fix $\epsilon$ sufficiently small and $L_0$ sufficiently large. We
choose $B_0$ large depending on $L_0$ and then $K_0$ large depending
on $B_0$. Let
\[
 j_0=L_0K_0/B_0,\quad d_0=\epsilon/j_0,\quad A_0=K_0\Lambda,\qquad
 \mathcal F_P=U+B_0\Lambda E_\varphi-A_0 b_{j_0}.
\]
We claim that $\mathcal F_P\le0$ in $\Omega_{d_0}$ for any
$P\in\mathcal P_m$. Clearly $\mathcal F_P=0$ on $\partial\Omega$.
Since $|U|\le C\Lambda$, $E_\varphi\le Cd_0^2$ by \eqref{eq:mixedbound} and
$K_0d_0=\epsilon B_0/L_0$, we have $\mathcal F_P\le0$ on $d=d_0$.

Suppose the maximum over $x\in\bar\Omega_{d_0}$, $P\in\mathcal P_m$
is positive and attained at $x_0$ for some $P$. We extend this $P$ by
\eqref{eq:movingframe}. By Lemmas~\ref{lem:energy} and~\ref{lem:collardiff},
at $x_0$ we have
\begin{align*}
 0\ge\cL\mathcal F_P
 &\ge c\cD_P+cA_0\sigma_{k-1}-C{\tilde f}^{m-1}-CA_0f\\
 &\quad +(cB_0\Lambda-CH-CA_0/j_0)R_E
        -C(1+H+B_0\Lambda)\sigma_{k-1} .
\end{align*}
Since $A_0/j_0=B_0\Lambda/L_0$ and $H\le \Lambda$, our choice of constants gives
\begin{equation}\label{eq:contact}
 \cD_P+A_0\sigma_{k-1}\le C{\tilde f}^{m-1}+C A_0 f .
\end{equation}
To justify \eqref{eq:contact} for $C^{3,1}$ data, suppose it fails
at $x_0$. Then $\cL\mathcal F_P$ has a strictly positive lower bound
almost everywhere near $x_0$. In fact, the second derivatives of the extended
tensor $\mathcal I$ are bounded almost everywhere, and for this fixed solution
the terms involving $\Omega_i$ and their symmetrized derivatives
tend to zero at $x_0$. This contradicts the local weak maximum
principle for $C^{1,1}$ functions.

Since $f={\tilde f}^m$, ${\tilde f}\le C$ and $A_0\ge1$, by \eqref{eq:contact} and
\eqref{eq:newton} we obtain at $x_0$
\[
 \cD_P\le CA_0{\tilde f}^{m-1},\quad \sigma_{k-1}\le C{\tilde f}^{m-1},\quad
 H\le C,\quad f/\sigma_{k-1}\ge c{\tilde f} .
\]
On the other hand, $\mathcal F_P(x_0)>0$ and $E_\varphi\le Cd^2$ imply
$U\ge cA_0d$ at $x_0$. Since $Q_b>0$, by \eqref{eq:bdgap} and \eqref{eq:transport}
we obtain for $K_0$ sufficiently large
\[
 d\le CQ/A_0,\qquad Q_b+|U|+|Z_b|_P^2\le CQ .
\]
Let $q'_\alpha=P:(\nabla_\alpha h)|_E$ and $r'=P:(\nabla_\mu h)|_E$.
Differentiating $\mathcal F_P$ in the tangential directions at $x_0$,
we have
\[
 q'=-vB_0\Lambda\nabla_E E_\varphi+U\nabla_E v+\nabla_E\mathcal R
          +2(\lambda C+(D_0)_E)P\mathbf{h} .
\]
By \eqref{eq:compression}, \eqref{eq:transport},
$|\nabla E_\varphi|\le Cd(1+H)$ and $|AP\mathbf{h}|_P\le\|A\|\,|\mathbf{h}|_P$ for any
bounded matrix $A$, we obtain $|q'|_P^2\le CQ$. Differentiating in
the direction $\mu$, we see that the corresponding terms are bounded
by $C(1+B_0\Lambda d)$. Since $\nabla_\mu b_{j_0}\ge c$, we have $r'\ge cA_0$.

We may assume that $P=\diag(p_\alpha)$ at $x_0$. By the Codazzi
equation, $r'=\sum_\alpha p_\alpha(\nabla_\alpha h)_{\alpha\mu}$.
Applying Lemma~\ref{lem:normal}, we get
\begin{equation}\label{eq:normalatmax}
 cA_0^2\le (r')^2
  \le C\{(f/\sigma_{k-1})^{-(m-1)}\cD_P+(H/Q)|q'|_P^2\}.
\end{equation}
Substituting the above estimates into \eqref{eq:normalatmax}, we get
$cA_0^2\le C\{(c{\tilde f})^{1-m}A_0{\tilde f}^{m-1}+1\}\le C'(A_0+1)$, a contradiction.
Thus $U\le A_0 b_{j_0}\le C\Lambda d$, which proves \eqref{eq:collar}.
\end{proof}

\section{An estimate for the mixed derivatives after a change of variables}\label{sec:scales}

To estimate the second term in \eqref{eq:introenergy}, we need to
improve \eqref{eq:mixedbound}. In Sections~\ref{sec:scales}--\ref{sec:high},
consider a sequence of solutions $u=u_j$ with
$\Lambda=\Lambda_j=1+\max_{\overline\Omega}H\to\infty$.

Let $x_0\in\partial\Omega$ be any given point. Take $(x_0,\varphi(x_0))$ as the origin. Fix the interior
normal $\epsilon_t$ to $\partial\Omega$ at $x_0$ and rotate the other axes
so that the first $N$ vectors are tangent to $\partial M_u$.
Suppose near the origin $\partial M_u$ is given by
\[
 {\bf F}(Y)=(Y,\rho(Y),\varphi(Y)),\qquad
 \rho(0)=\varphi(0)=0,\qquad D\rho(0)=D\varphi(0)=0
\]
in the new coordinates $(Y,t,z)$. Here and below $\varphi(Y)$ denotes the height
of the boundary graph in these coordinates. Put $Y_0=D_T\varphi(x_0)$
in the original coordinates. Since the boundary metric at $x_0$ is
$I+Y_0Y_0^t$, we may choose the $Y$-axes so that
$K_0:=D^2\rho(0)=\gamma(Y_0)K\gamma(Y_0)$. By \eqref{eq:cone} and
Proposition~\ref{prop:cone},
\begin{equation}\label{eq:chart}
 K_0-\theta_b I\in\Ga m,\qquad
 \theta_b\le Q:K_0\le C\quad(Q\in\mathcal P_m).
\end{equation}
Here $\|\rho\|_{C^{3,1}}+\|\varphi\|_{C^{3,1}}\le C$.
In a fixed neighborhood of the origin we can still write $M_u$ as
a graph $z=u(Y,t)$ with bounded gradient. In fact, the new vertical
vector has inner product at least $c>0$ with the upward normal at zero.
By \eqref{eq:modulus}, the differential of projection onto the new base
varies by at most $\varepsilon$ in a small neighborhood. Integrating
along curves in the original domain of length at most $C$ times the
distance between their endpoints, we find that the ratio of projected
to original distance is at least $c-C\varepsilon>0$.

Put $s_0=u_t(0)$, $\tilde u=u-s_0t$, $\tilde\varphi=\varphi-s_0\rho$,
$B=(D^2u)'(0)=D_Y^2\tilde\varphi(0)$ in the new base.
Put $p_0=S_m[B]$.
Since $D\tilde u(0)=0$, \eqref{eq:frame} gives at zero
\begin{equation}\label{eq:blocks}
 h=
 \begin{pmatrix}v_0B&v_0^2 \mathbf{u}_0\\v_0^2 \mathbf{u}_0^t&v_0^3 c\end{pmatrix},
 \qquad \mathbf{u}_0=D_Yu_t(0),\quad c=u_{tt}(0),\quad v_0=(1+s_0^2)^{-1/2}.
\end{equation}
Hence $h'(0)=v_0B$ and $B\in\Ga m$. Since a tangent vector of $\partial M_u$
projects onto $T\partial\Omega$, in estimating $\mathbf{u}_0$ we only need the
tangential and mixed derivatives in the original coordinates.
At the origin the first derivatives of the boundary metric vanish
and the second derivatives of $\mathbf F$ are normal. Hence
$Z=v_0D_Y(P:D^2\tilde\varphi)(0)$ by projecting the third derivatives
of $\mathbf F$ onto $\nu$. By \eqref{eq:mixedbound} and
Lemma~\ref{lem:bdmom}, we have
\begin{align}
 |\mathbf{u}_0|+|B|&\le C,\qquad
 f(0)+|S_{m+1}[B]|+S_m^{ij}[B](B^2)_{ij}\le Cp_0,\label{eq:budget}\\
 |Q^{1/2}D_Y(Q:D^2\tilde\varphi)(0)|^2
 &\le C(Q:B) \qquad(Q\in\Gamma_m^*,\ \tr Q=1).\label{eq:jets}
\end{align}
By a further rotation, as in \cite[Sections 5 and 6]{JW24}, we may assume that
\[
 B=\diag(b_1,\ldots,b_N),\qquad b_\alpha=u_{\alpha\alpha}(0)\ \text{(no sum)},\qquad
 b_1\le\cdots\le b_N .
\]
Write $b=\lambda'(B)=(b_1,\ldots,b_N)$ and $\delta_i^2=p_0/\sigma_{m-1;i}(b)$.
It follows from \eqref{eq:blocks} and \eqref{eq:introenergy} that
\begin{equation}\label{eq:energy}
 c=\mathcal E+\frac{f(0)}{v_0^{m+3}p_0}
       -\frac{\sigma_{m+1}(b)}{v_0^2p_0},\qquad
 \mathcal E=\sum_{\alpha=1}^N\frac{\sigma_{m-1;\alpha}(b)u_{\alpha t}(0)^2}{\sigma_m(b)}=\sum_{\alpha=1}^N\frac{u_{\alpha t}(0)^2}{\delta_\alpha^2}.
\end{equation}
In view of \eqref{eq:budget}, $|c-\mathcal E|\le C$. On the other
hand, by \eqref{eq:maximum} we can choose $x_0$ so that $H(x_0)\ge c_* \Lambda$.
Thus it suffices to prove $\mathcal E=o(\Lambda)$ at such points.

We shall make two changes of variables. In view of \eqref{eq:energy}, we first set
\begin{equation}\label{eq:natural}
\begin{gathered}
 P=\frac{(S_m^{ij}[B])}{\sum_l S_m^{ll}[B]},\qquad
 a=\pi=\frac{p_0}{\sum_l S_m^{ll}[B]},\\
 J_T=J=\pi P^{-1}=\diag(\delta_i^2),\qquad Q_*=p_0.
\end{gathered}
\end{equation}

For $k\ge3$, we also need to estimate some of the $u_{it}(0)$ separately. Let
$0\le r\le m-2$, $s=m-r$, $E=\{1,\ldots,N-r\}$ and $A=E^c$. Suppose
\[
 B=\diag(W,b_{n-r},\ldots,b_N),\qquad
 W\in\Ga{s},\quad a=\tr W,\quad a=o(b_{n-r})\quad (r>0),
\]
where $b_i>0$ for $i\in A$. As $s\ge2$, we have $|W|\le a$. In this case we take
\begin{equation}\label{eq:Qstar}
 J_T=\diag(aI_E,b_{n-r},\ldots,b_N),\qquad
 Q_A=\prod_{i\in A}b_i,\qquad Q_*=Q_A a^s .
\end{equation}
For $r=0$ the block on $A$ is absent and we have $a=\tr B$, $J_T=aI$ and $Q_A=1$.

In both cases, $aI\leq J_T\leq CI$, $p_0\le C Q_*$ and
$a^m\le C Q_*$. These inequalities follow from Lemma~\ref{lem:cuts}
and the Maclaurin inequality in \eqref{eq:natural}, and by expanding
$S_m[B]$ in \eqref{eq:Qstar}. Let $D=J_T^{1/2}$. We define
\begin{equation}\label{eq:flat}
\begin{gathered}
 \ell^2=a/\Lambda,\qquad Y=(a/\sqrt \Lambda)D^{-1}x,\qquad t=\ell^2\theta,\\
 q_j(x)=\rho(Y)/\ell^2,\qquad \sigma=\theta-q_j(x),\\
 U_j=\frac{\tilde u(Y,t)}{a\ell^2},\qquad
 F_j=\frac{\tilde\varphi(Y)}{a\ell^2},\qquad V_j=U_j-F_j .
\end{gathered}
\end{equation}
On each fixed set
\begin{equation}\label{eq:boxes}
              |x|\le R,\qquad 0\le\theta-q_j(x)\le T
\end{equation}
we use the coordinates $(x,\sigma)$ when taking limits up to the
boundary. As in \cite[Section 7]{JW24}, we write $\hat x=x_E=(x_1,\ldots,x_{N-r})$ and $\tilde x=x_A=(x_{n-r},\ldots,x_N)$. For $r=0$, $\hat x=x$ and $\tilde x$ is empty. The constants $C_{R,T}$ below may depend on $R$ and $T$.
Since $q_j(0)=0$, $Dq_j(0)=0$ and $|Y|\le\ell|x|$, we see from
Taylor's formula that, passing to a subsequence, $q_j$ converges
locally in $C^2$ to
\[
 q(x)=
 \begin{cases}
  \tfrac12 x^t P_\infty^{1/2}K_\infty P_\infty^{1/2}x
                           &\text{in \eqref{eq:natural}},\\
  \tfrac12 \hat{x}^t(K_\infty)_{EE}\hat{x} &\text{in \eqref{eq:Qstar}},
 \end{cases}
\]
where $K_\infty=\lim K_0$, $P_\infty=\lim P$. By \eqref{eq:chart}
we have $\Delta q=P_\infty:K_\infty\ge\theta_b$ in the first case and
$(K_\infty)_{EE}\in\Ga{s}$ in the second.

In Lemma~\ref{prop:return} below, we shall give sufficient conditions
on $V_j$ and $u$ to obtain
\begin{equation}\label{eq:goal}
 \frac{|P^{1/2}\mathbf{u}_0|}{\sqrt{\Lambda\pi}}\to0 \quad\text{in \eqref{eq:natural}},
 \qquad
 \frac{|(\mathbf{u}_0)_E|}{\sqrt{\Lambda a}}\to0 \quad\text{in \eqref{eq:Qstar}} .
\end{equation}
Note that in the first case $\mathbf{u}_0^tP\mathbf{u}_0/\pi=\mathcal E$.
If $\Lambda a\to\infty$, \eqref{eq:goal} follows from \eqref{eq:budget}.
Hence we may assume $\Lambda a\le C$ by passing to a subsequence.

We use the same comparison matrix for both changes of variables.
Set
\begin{equation}\label{eq:commonQ}
 \widehat B=B+2aI,\qquad Q=\frac{aD^{-2}}{\tr(aD^{-2})}.
\end{equation}
We have
\begin{equation}\label{eq:comparisonmatrix}
 D^2\le_m N\widehat B,\quad S_m[\widehat B]\ge cQ_*,
 \quad |BD^{-1}|\le C,\quad Q\in\mathcal P_m,\quad Q:B\le Ca .
\end{equation}
Indeed, in \eqref{eq:natural}, $Q=P$, $P:B=m\pi$ and
$|BD^{-1}|^2=S_m^{ij}[B](B^2)_{ij}/p_0$ by definition (using the Frobenius norm).
The first inequality follows by averaging $B-\delta_i^2\epsilon_i\epsilon_i^t\in\clGa m$ over $i$ as in Lemma~\ref{lem:cuts}.
In \eqref{eq:Qstar}, $D^2\leq \widehat B\leq 3D^2$ for large $j$
since $|W|\le a$. The entries of $aD^{-2}$ are nonincreasing and
equal to one on $E$. Thus $Q$ is a positive combination of normalized
projections onto the first $i$ axes, $N-r\le i\le N$, and the assertion
follows by compression. In both cases $\tr(aD^{-2})\asymp1$.

Put $\Phi=D_Y^2\tilde\varphi$, $E_j=\Phi(Y)-B$, and
$e=\sqrt a D^{-1}\xi$, $|\xi|\le1$. We claim that on $|x|\le R$,
\begin{equation}\label{eq:freezing}
 \pm E_j\le_m C_R \Lambda^{-1/2}\widehat B,\qquad
 \pm\sqrt a\,\partial_e\Phi(Y)\le_m C_R\widehat B .
\end{equation}
For $P'\in\mathcal P_m$, put $\zeta_{P'}=D_Y(P':\Phi)(0)$.
Apply \eqref{eq:jets} to $Q$ and $(P'+Q)/2$. By linearity and
$ee^t\leq C Q$, we get
\[
 |e\cdot \zeta_{P'}|^2\le C(P':B+Q:B)\le C P':\widehat B .
\]
Since $P':\widehat B\ge 2a$ and $Y=\ell\sqrt a D^{-1}x$,
Taylor's formula gives \eqref{eq:freezing} by duality.
In \eqref{eq:natural} we have $aI\le_m B$, hence
$\widehat B\le_m3B$ and $P:\Phi(Y)/a=m+o(1)$, also for $m=1$.

For both choices of $D$, Taylor's formula, \eqref{eq:comparisonmatrix}
and $|Y|\le R\ell$ give
\begin{equation}\label{eq:boundarygrad}
 |D_Y\tilde\varphi(Y)|\le |BY|+C|Y|^2\le C_Ra/\sqrt \Lambda .
\end{equation}

Finally we estimate $f$ on \eqref{eq:boxes}. Since the derivative of
the original distance along the graph in the new $t$ direction is
bounded below by a positive constant, we have $d\asymp t-\rho(Y)$.
By \eqref{eq:leafsource}, $|D({\tilde f}\circ{\bf F})(0)|\le C\sqrt{{\tilde f}({\bf F}(0))}$.
Taylor's formula there and the Lipschitz bound for ${\tilde f}$ over a segment
of length $O(d)$ to the boundary give
\begin{equation}\label{eq:boxsource}
 {\tilde f}\le C\big(p_0^{1/m}+|Y|^2+d\big)\le C_{R,T}Q_*^{1/m},
 \qquad f\le C_{R,T}Q_* .
\end{equation}

Write $V=V_j$ and put
\begin{equation}\label{eq:common}
\begin{gathered}
 \mathcal J=\diag(J_T,\Lambda),\qquad S=\mathcal J^{1/2},\\
 h_*=t-\rho(Y)=\ell^2\sigma,\qquad
 (Y,t)=\frac a{\sqrt \Lambda}S^{-1}(x,\theta).
\end{gathered}
\end{equation}
For a unit vector $\xi$ take $e=\sqrt a\,D^{-1}\xi$ as above.
Then $e=P^{1/2}\xi$ in \eqref{eq:natural}. In \eqref{eq:Qstar}
we take $\xi_A=0$, so that $e=\xi$ is a unit vector in $E$.
The following lemma will be used in both cases.

\begin{lemma}\label{prop:return}
Let $\Lambda\to\infty$ and $\Lambda a\le C$. Suppose that, on any fixed set
\eqref{eq:boxes},
\begin{equation}\label{eq:flatinput}
 V_j\longrightarrow0\ \text{in }C^1,\qquad
 |D_Yu|\le C_{R,T}a/\sqrt \Lambda,\qquad |u_t-s_0|\le C_{R,T}a .
\end{equation}
Suppose also that $h\geq -C_{R,T}I$ on these sets. Then

\begin{equation}\label{eq:return}
                    \frac{|D_eu_t(0)|}{\sqrt{\Lambda a}}\longrightarrow0
\end{equation}
uniformly in $e$ as above. In particular, \eqref{eq:goal} holds.
\end{lemma}

Let $\tau_\beta=\partial_{Y_\beta}+\rho_\beta\partial_t$ and
$\tau_e=\sum_{\beta=1}^N e^\beta\tau_\beta$ for $e=(e^1,\ldots,e^N)$.
To prove Lemma~\ref{prop:return}, we consider
$q_e=\tau_e(u-\varphi)=\nabla'_e u-\varphi_e$, where $\varphi(Y)$ is independent of $t$ and $\nabla'_e u=u_e+\rho_e u_t$. Differentiating $u(Y,\rho(Y))=\varphi(Y)$
in the direction $e$, we have $q_e=0$ on $t=\rho(Y)$. Since
$D\rho(0)=0$, $(q_e)_t(0)=D_eu_t(0)$. By \eqref{eq:flat} and
\eqref{eq:flatinput}, we obtain
\begin{equation}\label{eq:qsmall}
 \frac{q_e}{a\ell}=\partial_\xi V+(\partial_\xi q_j)V_\theta=o(1).
\end{equation}
In estimating $Lq_e$, we have to deal with the term
$G^{\alpha\beta}(\tilde\varphi_e)_{\alpha\beta}$. For this purpose, we construct
a barrier as follows.

We record a consequence of the rank one expansion. If $X-\delta D^2\in\Ga m$
and $|XD^{-1}|\le C$ for some $\delta>0$, then
\begin{equation}\label{eq:lift}
                   S_{m+1}[X]\ge-C_\delta S_m[X].
\end{equation}
In fact $X-\delta Dee^tD\in\Ga m$ for every unit vector $e$, so
$DS_XD\leq \delta^{-1}S_m[X]I$ with $S_X=(S_m^{ij}[X])$.
Thus $\tr(S_XX^2)\le\delta^{-1}S_m[X]|XD^{-1}|^2$ and
\eqref{eq:lift} follows from Newton's identity.

\begin{lemma}\label{lem:barrier}
Under the assumptions of Lemma~\ref{prop:return}, put
\[
 u_*=s_0t+\tilde\varphi(Y)-C_0 a h_*+\Lambda h_*^2,\qquad
 \mathcal H=G^{ij}(u_*)_{ij} ,
\]
where the coefficients $G^{ij}$ are evaluated at the solution.
There exists a positive constant $C_0$ independent of $j$ such that,
for $|x|\le1$, $0\le\sigma\le1$ and $j$ sufficiently large,
\begin{align}
 \mathcal H &\ge c\,G^{ij}\mathcal J_{ij}\ge c'a\sigma_{k-1},\qquad
 |G^{\alpha\beta}(\tilde\varphi_e)_{\alpha\beta}|\le C\mathcal H/\sqrt a,\label{eq:pay}\\
 \mathcal H &\ge c f^{m/k}(\Lambda Q_*)^{1/k},\qquad
 f/\mathcal H\le C\Lambda^{-1/k}.\label{eq:payf}
\end{align}
\end{lemma}

\begin{proof}
Let $\widehat\gamma$ be given by \eqref{eq:frame}. We first prove that for
$\delta,\epsilon>0$ sufficiently small and $C_0$ sufficiently large,
$v \widehat\gamma U_\pm \widehat\gamma^t\in\Ga k$, where
\[
 U_\pm=D^2u_*-\delta \mathcal J
          \ \pm\epsilon\sqrt a\,\diag(D^2\tilde\varphi_e,0).
\]
Since $2\Lambda(-D\rho,1)^{\otimes2}\geq
\diag(-2\Lambda D\rho\otimes D\rho,\Lambda)$, one has
\begin{align*}
 U_\pm&\geq \diag(X_\pm,(1-\delta)\Lambda),\\
 X_\pm&=B_\pm+a\alpha D^2\rho-2\Lambda D\rho\otimes D\rho,\qquad
 \alpha=C_0-2\sigma,\\
 B_\pm&=D^2\tilde\varphi-\delta J_T
                 \pm\epsilon\sqrt a\,D^2\tilde\varphi_e .
\end{align*}
Note that $\Lambda|D\rho|^2\le Ca$ and $|X_\pm|\le C$ for fixed $C_0$.
By \eqref{eq:frame}, the tangential, mixed and last entries of
$\widehat\gamma \diag(X_\pm,(1-\delta)\Lambda)\widehat\gamma^t$ are respectively
$X_\pm+O(|p_Y|^2)$, $O(|p_Y|)$ and a quantity bounded below by $c\Lambda$.
Using $|p_Y|\le Ca/\sqrt \Lambda$ and the Cauchy inequality, we have
\begin{equation}\label{eq:matrixtrial}
 \widehat\gamma U_\pm \widehat\gamma^t\geq \diag(X_\pm-o(a)I,c_*\Lambda).
\end{equation}
Put $B_* = B_\pm+2aI$. By \eqref{eq:comparisonmatrix} and
\eqref{eq:freezing}, fixing $\delta,\epsilon$ small and taking $j$ large,
\[
 B_*-\delta D^2\ge_m\tfrac12\widehat B,\qquad
         S_m[B_*]\ge cQ_* .
\]
Here $|B_*D^{-1}|\le C$ since $|BD^{-1}|\le C$, $|E_j|\le C\ell$,
$D\geq \sqrt a I$ and $|D_Y^3\tilde\varphi|\le C$.
Consequently \eqref{eq:lift} applies to $B_*$.
By \eqref{eq:chart} choose $\theta_2,L_1>0$ so that
$\diag(D^2\rho-\theta_2 I,L_1)\in\Ga k$ near zero.
Since $\Lambda|D\rho|^2\le Ca$, taking $C_0$ large and then $\Lambda$ large gives
\[
 \widehat\gamma U_\pm \widehat\gamma^t\geq \diag(B_*,c_*\Lambda/2)
                      +a\alpha\diag(D^2\rho-\theta_2 I,L_1).
\]
The first matrix on the right belongs to $\Ga k$ and its $k$th
symmetric function is bounded below by $c\Lambda Q_*$, by \eqref{eq:lift}.
Thus the assertion holds for both signs, with
$\sigma_k(v\widehat\gamma U_\pm \widehat\gamma^t)\ge c\Lambda Q_*$. Contracting with $(\sigma_k^{ij})$ and using
$\sigma_k^{ij}Z_{ij}\ge k f^{m/k}\sigma_k(Z)^{1/k}$ for $Z\in\Ga k$, we obtain
\eqref{eq:pay} and the first inequality in \eqref{eq:payf}.
The second follows from \eqref{eq:boxsource}.

\end{proof}

\begin{proof}[Proof of Lemma~\ref{prop:return}]
We first estimate the derivatives of $f$. In the coordinates
$(Y,t,z)$ write $E_0=\epsilon_{n+1}=((E_0)_Y,0,(E_0)_z)$ for the original vertical unit vector.
At any given point on the graph fix $h_*=t-\rho(Y)$ and
$z_*=u(Y,t)-\varphi(Y)$. Since $|z_*|\le Ch_*$, the surface
$\mathbf F(Y')+h_* \epsilon_t+z_* \epsilon_z$ lies in $\overline\Omega\times\R$
for $|Y'|$ small. In fact, $\epsilon_t$ is the original interior normal
at zero and the signed distance after translation is
$h_*+O(|Y'|h_*+h_*^2)$. Applying \cite[Lemma~3.1]{Blocki} to the
restrictions of $\tilde f$ to this surface and to the original vertical
line, we obtain
\begin{equation}\label{eq:translated}
 |D_{Z_e}f|+|D_{E_0} f|\le C{\tilde f}^{m-1/2},\qquad
 Z_e=(e,\rho_e,\varphi_e).
\end{equation}
Here $D_{E_0} f=f_u$ in the original coordinates. In general
\eqref{eq:translated} gives no such estimate for $f_z$ in the rotated coordinates. To eliminate $f_z$, let
\[
 B_{E_0}=(E_0)_z-(E_0)_Y\cdot D_Yu,\quad Q_e=q_e/B_{E_0},\quad
 L'=L+2G^{ij}(\log B_{E_0})_i\partial_j.
\]
Since $vB_{E_0}$ is the original vertical component of the unit normal,
$B_{E_0}\ge c>0$. From \eqref{eq:lin} we obtain
$LB_{E_0}=f_zB_{E_0}-D_{E_0} f$. Extending the boundary functions constantly
in $t$ and writing $U=D^2u$, we have
\begin{align*}
 Lq_e={}&D_{Z_e}f+f_zq_e+2G^{ij}u_{jt}\partial_i\rho_e
                 +(u_t-s_0)L\rho_e-L\tilde\varphi_e,\\
 Lq_e={}&B_{E_0} L'Q_e+Q_e LB_{E_0}.
\end{align*}
Combining the last two identities, we obtain
\begin{equation}\label{eq:quot}
 B_{E_0} L'Q_e=D_{Z_e}f+Q_eD_{E_0}f+
 2G^{ij}u_{jt}\partial_i\rho_e+(u_t-s_0)L\rho_e-L\tilde\varphi_e .
\end{equation}
Denote by $\beta=(G^i)$ and $\beta'=\beta-2(G^{ij}) U((E_0)_Y,0)^t/B_{E_0}$
the coefficients of the first order terms of $L$ and $L'$,
respectively. We estimate the last row and column of $W=(G^{ij}) U$.
Since $h\geq -CI$, $\sigma_k^{ij}h_{ij}=kf$ and $f\le C\sigma_{k-1}$, diagonalizing $h$
we get $|(\sigma_k^{ij})h|\le C\sigma_{k-1}$. Thus by \eqref{eq:pull},
$|W|\le C\sigma_{k-1}$ and $|U(G^{ij}) U|\le |U||W|\le C\Lambda\sigma_{k-1}$. By the Cauchy inequality
and \eqref{eq:pay},
\[
 |W^t\epsilon_t|^2\le G^{tt}\tr(U(G^{ij}) U)\le C\Lambda\sigma_{k-1}G^{tt}
          \le C\mathcal H^2/a ,
 \qquad \mathcal H\ge c(a\sigma_{k-1}+\Lambda G^{tt}).
\]
Here $\epsilon_t$ is the last coordinate vector in the base. Since
$W\gamma^2=\gamma^2 W^t$ and
$\gamma^2 \epsilon_t=v^2(1+|p_Y|^2)\epsilon_t+O(|p_Y|)$, where $p_Y=D_Yu$, we obtain
\[
 |W\epsilon_t|\le C(|W^t\epsilon_t|+|p_Y|\sigma_{k-1})\le C\mathcal H/\sqrt a .
\]
It follows from \eqref{eq:lin}, \eqref{eq:flatinput} and \eqref{eq:payf} that
\begin{equation}\label{eq:driftbound}
 |\beta|+|\beta'_t|\le C\mathcal H/\sqrt a,\qquad |\beta'_Y|\le C\sigma_{k-1} .
\end{equation}

Let us return to the variables $(x,\theta)$ and put
\[
 \widehat L=\widehat G^{ij}\partial_{ij}+\widehat G^i\partial_i,\qquad
 (\widehat G^{ij})=S(G^{ij}) S/\mathcal H,\qquad
 (\widehat G^i)=a S\beta'/(\sqrt \Lambda\,\mathcal H).
\]
By \eqref{eq:pay} and \eqref{eq:driftbound},
\[
 \sum_i\widehat G^{ii}\le C,\qquad
 |(\widehat G^i)|\le C(\sqrt a+\Lambda^{-1/2})=o(1).
\]

On the other hand, by \eqref{eq:payf} and $f={\tilde f}^m\le CQ_*$, we have
\[
 \frac{\ell {\tilde f}^{m-1/2}}{\mathcal H}
 \le C\sqrt a\,Q_*^{-1/(2m)}\Lambda^{-1/2-1/k}
 \le C\Lambda^{-1/2-1/k}.
\]
Indeed ${\tilde f}^{m-1/2}/f^{m/k}={\tilde f}^{m/k-1/2}$ has nonnegative exponent.
By \eqref{eq:pay}, the estimate for $W\epsilon_t$ and \eqref{eq:driftbound},
\[
 |G^{ij}u_{jt}\partial_i\rho_e|+|(u_t-s_0)L\rho_e|+
 |L\tilde\varphi_e|\le C\mathcal H/\sqrt a .
\]

It follows from \eqref{eq:translated}, \eqref{eq:quot} and
Lemma~\ref{lem:barrier}, since $\ell/\sqrt a=\Lambda^{-1/2}$, that
\begin{equation}\label{eq:residual}
 \left|\widehat L\left(\frac{Q_e}{a\ell}\right)\right|
 =\frac{\ell}{\mathcal H}|L' Q_e|=o(1).
\end{equation}

We are now in a position to estimate $D_eu_t(0)$. Let
\[
 \Psi_0=(u-u_*)/(a\ell^2)=V+C_0\sigma-\sigma^2 .
\]
Since $V=0$ on $\{\sigma=0\}$, by \eqref{eq:flatinput} we have
$\Psi_0\ge\sigma$ for $j$ large. By $G^{ij}u_{ij}=kf$ and \eqref{eq:payf},
\[
 \widehat L\Psi_0=kf/\mathcal H-1+\widehat G^i(\Psi_0)_i\le-1/2 .
\]
Let $\omega=\{|x|<1,\ 0<\sigma<1\}$ and $\Psi=|x|^2+L_1\Psi_0$.
Choosing $L_1$ sufficiently large, we have $\widehat L\Psi\le-1$
in $\omega$, $\Psi\ge0$ on $\{\sigma=0\}$ and $\Psi\ge1$ on the
remaining part of $\partial\omega$. Hence by \eqref{eq:qsmall} and
\eqref{eq:residual} we can choose $\varepsilon_j\to0$ such that
\[
 \widehat L\left(\pm Q_e/(a\ell)-\varepsilon_j\Psi\right)\ge0
 \quad\text{in }\omega,\qquad
 \pm Q_e/(a\ell)\le\varepsilon_j\Psi\quad\text{on }\partial\omega .
\]
It follows from the maximum principle that $|Q_e|/(a\ell)\le
\varepsilon_j\Psi$ in $\omega$. Since equality holds at the origin
and $0<\Psi_\theta(0)\le C$, we obtain
\[
 \frac{|D_eu_t(0)|}{B_{E_0}(0)\sqrt{\Lambda a}}=
 \left|\partial_\theta\frac{Q_e}{a\ell}(0)\right|\le C\varepsilon_j .
\]
Since $B_{E_0}(0)\le C$ and the estimates are uniform in $\xi$, this proves \eqref{eq:return}.
\end{proof}

For later use, let $\widehat\gamma,S$ be given by \eqref{eq:frame}, \eqref{eq:common},
respectively. If $p_Y=\Lambda^{-1/2}D\chi$, $|\chi|+|p_t|\le C$ and
$U=SJS$ with $J$ symmetric and $\|(D^2,0)J\|\le C$, then
\begin{equation}\label{eq:metric}
 S^{-1}\widehat\gamma U\widehat\gamma^tS^{-1}=L_0JL_0+O(\Lambda^{-1}),\qquad
 L_0=\diag(I,v\omega).
\end{equation}
This follows from
\[
 S^{-1}\widehat\gamma S=L_0-\frac1\Lambda
 \begin{pmatrix}\chi/(\omega^2+\omega)\\ vp_t/\omega\end{pmatrix}
 (\chi^tD^2,0).
\]
We point out that the first $n-1$ rows of $J$ need not be bounded
in the proof of Lemma~\ref{lem:limit} below.

\section{The limiting equation}\label{sec:scalar}

In view of Lemma~\ref{prop:return}, we shall show that the limit
of $V_j$ vanishes identically. Let $E=\{1,\ldots,N-r\}$, $A=E^c$,
also denoting by $A,E$ the corresponding coordinate subspaces.
In \eqref{eq:Qstar} set $s=m-r$ and $B_*=\lim W/a$, passing to
a subsequence since $|W|\le a$.

In the case of \eqref{eq:natural}, suppose
$0\le r\le m-1$, $P_{ii}\to0$ for $i\in A$ and, locally uniformly for symmetric
matrices $L$ on $E$,
\begin{equation}\label{eq:affine}
 \frac{S_m[B+D(L\oplus 0_A)D]}{p_0}\longrightarrow 1+\tr L .
\end{equation}
We take $s=1$ and $B_*=I_E/\dim E$ in this case.
Note that for $k=2$ we have $r=0$
and the left hand side of \eqref{eq:affine} is precisely $1+\tr L$.
It follows from \eqref{eq:chart} and \eqref{eq:flat} that in both cases
$q=\lim q_j$ depends only on $\hat{x}$ and $D_E^2 q\in\Ga s$.

For symmetric matrices on $E\times\R$, we define the cone
$\mathcal C_s$ by
\begin{equation}\label{eq:limitcone}
 \begin{pmatrix}L&z\\z^t&c\end{pmatrix}\in\mathcal C_s
 \quad\Longleftrightarrow\quad
 \begin{cases}
 c>0,\ L-zz^t/c\in\clGa s,\quad\text{or}\\
 c=0,\ z=0,\ L\in\clGa s .
 \end{cases}
\end{equation}
We say that a continuous function is $\mathcal C_s$-harmonic if the
Hessian of each test function touching it from above belongs to
$\mathcal C_s$, and that of each test function touching it from below
does not belong to the interior of $\mathcal C_s$. The interior is
given by $c>0$ and $L-zz^t/c\in\Ga s$.

\begin{lemma}\label{lem:limit}
Let $V_j$ be defined by \eqref{eq:flat} with $D$ and $A$ as above.
Suppose that on each set \eqref{eq:boxes}, $|D_Yu|\le C_{R,T}a/\sqrt \Lambda$
and $V_j$ converges to $V$ in $C^1$ up to the boundary in the variables
$(x,\sigma)$. Assume that $V$ is independent of $\tilde{x}$ and belongs to
$W^{2,p}_{\rm loc}$ in $(\hat{x},\theta)$ for any $1<p<\infty$.
If the following inequalities hold almost everywhere,
\begin{equation}\label{eq:growth}
 0\le V_{\theta\theta}\le C,\qquad
 \Delta_E V(\hat{x},q(\hat{x})+\sigma)\le C_R(1+\sigma)
 \quad (|\hat{x}|\le R,\ \sigma>0),
\end{equation}
then $V\equiv0$.
\end{lemma}

\begin{proof}
In order to apply Lemma~\ref{lem:rigid}, we first prove that
$U=V+\hat{x}^tB_*\hat{x}/2$ is $\mathcal C_s$-harmonic in $\{\theta>q(\hat{x})\}$.
Suppose that $\Phi$ touches $V$ strictly from above or below at
$(\hat{x}^0,\theta_0)$ in this set. Denote the blocks of $D^2\Phi$ at this
point by $L,z,c$ as in \eqref{eq:limitcone}. Since $V$ is independent
of $\tilde{x}$, adding $\pm\varepsilon|\tilde{x}|^2/2$, respectively, we obtain
points of contact with $V_j$ near $(\hat{x}^0,0,\theta_0)$ after adjusting
the constant. Thus the test function for $u$ is
\[
 s_0t+\tilde\varphi(Y)+a\ell^2
 \{\Phi(\hat{x},\theta)\pm\varepsilon|\tilde{x}|^2/2+\text{constant}\}.
\]
At the point of contact its gradient is $Du$. Extending $L,z$ by zero
on $A$, we find that its Hessian in $(Y,t)$ is
\[
 \begin{pmatrix}
 B+E_j+D(L+O(\varepsilon)+o(1))D&\sqrt \Lambda D(z+o(1))\\
 \sqrt \Lambda (z+o(1))^tD & \Lambda(c+o(1))
 \end{pmatrix},
 \qquad E_j=D^2\tilde\varphi(Y)-B ,
\]
where we let $j\to\infty$ with $\varepsilon$ fixed. Note that
$|BD^{-1}|\le C$ by \eqref{eq:budget} for \eqref{eq:natural} and by
$|W|\le a$ for \eqref{eq:Qstar}. Also $|E_jD^{-1}|\le C_R\ell/\sqrt a$
and $\sqrt \Lambda|D^{-1}D_Yu|\le C_{R,T}$. Thus we may apply
\eqref{eq:metric}. Writing
\[
 \frac{h_{\rm test}}v=
 \begin{pmatrix}C&\sqrt \Lambda D\zeta\\ \sqrt \Lambda\zeta^tD&\Lambda\beta\end{pmatrix},
\]
we obtain $\zeta=v\omega z+o(1)$, $\beta=(v\omega)^2c+o(1)$, and
the error in the horizontal block is $D\,O(\Lambda^{-1})D$.
For $c>0$ we therefore have
\begin{equation}\label{eq:schur}
\begin{gathered}
 F=C-D\zeta\zeta^tD/\beta
  =B+E_j+D(L_0\oplus 0_A+R_j)D,\\
 L_0=L_E-z_Ez_E^t/c,\quad |R_j|\le C\varepsilon+o(1).
\end{gathered}
\end{equation}

We claim that $B_*+L_0\in\clGa s$ provided a matrix $F$ as in
\eqref{eq:schur} belongs to $\Ga m$ for each sufficiently small
$\varepsilon>0$ and all $j\ge j_0(\varepsilon)$. On the other hand,
if $B_*+L_0\in\Ga s$, there is a constant $\delta>0$ such that
for small $\varepsilon$ and large $j$,
\begin{equation}\label{eq:strictschur}
 F-2\delta D^2\in\Ga m,\qquad
 S_m[F-\delta D^2]\ge c_\delta Q_* .
\end{equation}

Set $J=B+D(L_0\oplus 0_A)D$. By \eqref{eq:comparisonmatrix},
\eqref{eq:freezing} and \eqref{eq:schur}, for $t\ge0$ small we have
\[
 J-\eta\widehat B\ \le_m\ F-tD^2\ \le_m\ J+\eta\widehat B,\qquad
 0\le\eta\le C(\varepsilon+t)+o(1).
\]
For \eqref{eq:Qstar} we may replace $\widehat B$ by $3D^2$.
If $F\in\Ga m$, compress the upper bound with $t=0$ to $E$,
divide by $a$ and let $j\to\infty$, then $\varepsilon\to0$.
This gives $B_*+L_0\in\clGa s$. Conversely the lower bound is now
the block diagonal matrix with blocks
$a(W/a+L_0-3\eta I_E)$ and $(1-3\eta)\diag(b_i)_{i\in A}$.
When $B_*+L_0\in\Ga s$ the first $r$ symmetric functions are positive
for large $j$, and for $1\le d\le s$,
\[
 \frac{S_{r+d}[J-3\eta D^2]}{Q_Aa^d}
       =S_d[B_*+L_0]+O(\eta)+o(1).
\]
Indeed, terms omitting an index of $A$ contribute $O(a/b_{n-r})$
if $r>0$. This proves \eqref{eq:strictschur}.

For \eqref{eq:natural} we may replace $\widehat B$ by $3B$ and
absorb the factor three in $\eta$. By \eqref{eq:affine} and homogeneity, applying
$S_m$ to the two bounds and dividing by $p_0$, we obtain
\[
 (1\pm\eta)^m\{1+\tr L_0/(1\pm\eta)\}+o(1).
\]
If $F\in\Ga m$, we take $t=0$ in the upper bound and let $j\to\infty$,
then $\varepsilon\to0$, to get $1+\tr L_0\ge0$. If $1+\tr L_0>0$,
replace $L_0$ in the lower bound by $\alpha L_0$, $0\le\alpha\le1$.
For $\eta$ small and $j$ large, the above quotient has a uniform
positive lower bound. Since the matrix belongs to $\Ga m$ for
$\alpha=0$, it belongs to $\Ga m$ also for $\alpha=1$.
By monotonicity we get \eqref{eq:strictschur}. This proves the claim.

Now suppose $\Phi$ touches $V$ from above. By admissibility
$h_{\rm test}\in\Ga k$, so taking the trace gives $c\ge0$.
If $c>0$, we restrict $h_{\rm test}/v$ to the hyperplane
$(y,-\zeta^tDy/(\sqrt \Lambda\beta))$. In an orthonormal frame we have
\[
 \gamma_* F\gamma_*\in\Ga m,\qquad \gamma_*=(I+D\zeta\zeta^tD/(\Lambda\beta^2))^{-1/2}.
\]
Since $\gamma_*-I=D\,O(\Lambda^{-1})D$ and $|FD^{-1}|\le C$, we get
$\gamma_* F\gamma_*=F+D\,O(\Lambda^{-1})D$. Applying our claim to $\gamma_* F\gamma_*$ gives
$B_*+L_E-z_Ez_E^t/c\in\clGa s$. For $c=0$, we add a small positive
multiple of $(\theta-\theta_0)^2$ to $\Phi$. Taking the trace and
letting this multiple go to zero, we obtain $z_E=0$ and then
$B_*+L_E\in\clGa s$.

Suppose $\Phi$ touches $V$ from below. If $c>0$ and
$B_*+L_E-z_Ez_E^t/c\in\Ga s$, we take $X=F-\delta D^2$ with $\delta$
as in \eqref{eq:strictschur}. Completing the square, we have
\[
 h_{\rm test}/v\geq \diag(X,c_1\Lambda),\qquad
 0<c_1<\frac{\beta^2\delta}{|\zeta|^2+\beta\delta},
\]
where $c_1$ is independent of $j$. Indeed, the Schur complement
of the difference is
$D(\delta I-c_1\zeta\zeta^t/(\beta(\beta-c_1)))D\geq 0$.
By \eqref{eq:strictschur}, $X-\delta D^2\in\Ga m$. As
$|XD^{-1}|\le C$, \eqref{eq:lift} gives
$S_{m+1}[X]\ge-C_\delta S_m[X]$.

Thus for large $j$, $\diag(X,c_1\Lambda)\in\Ga k$ and by ellipticity
$f\ge\sigma_k(h_{\rm test})\ge c_2\Lambda Q_*$, contradicting
\eqref{eq:boxsource}. This proves that $U$ is $\mathcal C_s$-harmonic.

Since $V(x,q(x))=0$ and $V_\theta(0,0)=0$ by
\eqref{eq:flat}, Lemma~\ref{lem:rigid} gives $U=\hat{x}^tB_*\hat{x}/2$.
This proves the lemma.
\end{proof}

\section{The double normal derivative on the boundary}\label{sec:high}

In this section we prove the following extension of
\cite[Theorem 1.6]{JW22} to nonhomogeneous boundary values.

\begin{theorem}\label{thm:second}
Suppose $\partial\Omega\in C^{3,1}$, $\varphi\in C^{3,1}(\partial\Omega)$,
$f\ge0$ and \eqref{eq:root}, \eqref{eq:cone} hold. Let $u$ be a smooth
solution of \eqref{eq:pde} such that $\kappa[M_u]\in\Ga k$ on
$\overline\Omega$ and $\|u\|_{C^1(\overline\Omega)}\le L$. Then we have
\begin{equation}\label{eq:main}
 \max_{\partial\Omega}|u_{\nu_\Omega\nu_\Omega}|\le C,\qquad
 \max_{\overline\Omega}|D^2u|\le C,
\end{equation}
where the positive constant $C$ depends only on $n,k,L,\theta_b$, the
$C^{3,1}$ geometry of $\partial\Omega$, $\|\varphi\|_{C^{3,1}(\partial\Omega)}$
and $\|{\tilde f}\|_{C^{1,1}(\overline\Omega\times[-L-1,L+1])}$ and is
independent of $\inf_{\overline\Omega} f(x,u(x))$.
\end{theorem}

Suppose $\Lambda=\Lambda_j\to\infty$. By \eqref{eq:energy} it suffices to prove that
along any sequence of boundary points
\begin{equation}\label{eq:highgoal}
                 \sum_{i=1}^N u_{it}(0)^2/\delta_i^2=o(\Lambda).
\end{equation}
We use the same compactness argument for all $k$. For $k=2$,
$\delta_i^2=\tr B$ for every $i$ and only \eqref{eq:natural} is needed.
For $k\ge3$ the $\delta_i$ may have different orders.

For $B$ as in Section~\ref{sec:scales}, write
$t_r=t_r(B)=\sum_{i=1}^{N-r}b_i$ with $b_1\le\cdots\le b_N$.
In a frame diagonalizing $B$, let $E=\{1,\ldots,N-r\}$, $A=E^c$,
$W=B_{EE}$. Write $\sigma_{m-1;i}=\sigma_{m-1;i}(b)=S_m^{ii}[B]$ for each $i$. For $m\ge2$ we shall prove
\begin{equation}\label{eq:indmat}
 \mathbf{u}_0\mathbf{u}_0^t\leq \varepsilon_j \Lambda(B+2t_r I),\qquad
 \varepsilon_j\to0,\qquad 0\le r\le m-2,
\end{equation}
uniformly on $\partial\Omega$. In this range $W\in\Ga{m-r}\subseteq\Ga2$,
so $|W|\le t_r$ and $B+2t_r I\geq t_r I$. We write the induction
hypothesis in this form to use it at nearby points in the same frame.

\begin{lemma}\label{lem:decay}
Suppose that along a sequence of boundary points one of the following
conditions holds.
\begin{enumerate}
\item[(1)] We use \eqref{eq:Qstar} with $0\le r\le m-2$ and
$t_r=o(b_{n-r})$ if $r>0$.
\item[(2)] We use \eqref{eq:natural} with $0\le r\le m-1$.
Assume \eqref{eq:affine} and, if $r>0$,
\begin{equation}\label{eq:selected}
 b_{n-r}>0,\qquad |W|=o(b_{n-r}),\qquad
 \delta_i^2\asymp b_i\quad(i\in A).
\end{equation}
\end{enumerate}
For $r>0$, assume also that \eqref{eq:indmat} holds on $\partial\Omega$
with $r$ replaced by $r-1$. Then we have
\begin{equation}\label{eq:relreturn}
 |(\mathbf{u}_0)_E|^2=o(\Lambda t_r)\quad\text{in (1)},\qquad
 \mathbf{u}_0^tP \mathbf{u}_0=o(\Lambda\pi)\quad\text{in (2)}.
\end{equation}
\end{lemma}

\begin{proof}
By \eqref{eq:budget} we need only consider $\Lambda a\le C$. In (1),
$a=t_r$. In (2), restricting $B-\pi I\in\clGa m$ to $E$, we get
$a\dim E\le t_r$ by Lemma~\ref{lem:cuts}. If $r>0$, in either case
$t_r=o(b_{n-r})$ and $D_{ii}^2\asymp b_i$ for $i\in A$.
In particular, $P_{ii}\to0$ on $A$ in (2).

Take $Q$ as in \eqref{eq:commonQ}. By \eqref{eq:freezing} and
\eqref{eq:comparisonmatrix}, $Q:D^2\tilde\varphi/a$ converges locally
uniformly to $(r+1)/(N-r)$ in (1) and to $m$ in (2).

In the following, we work on the sets \eqref{eq:boxes} and take $O$
and $o$ uniformly for fixed $R,T$. Denote $A_u=D_Y^2u$, $\mathbf{u}=D_Yu_t$,
$c_u=u_{tt}$ and $p_Y=D_Yu$. Let $C_L$ be the restriction of $h$
to the level surface of the original distance $d$ on the graph in an
orthonormal frame.

We first observe that if the restriction of $h$ to a subspace of
dimension at least $n-k+1$ has norm bounded by $L$, then
$h\geq -(n-k)LI$. In fact, take a unit eigenvector corresponding
to the least eigenvalue and $n-k$ orthonormal vectors in the subspace
perpendicular to this eigenvector. The trace of $h$ on their span
is positive by admissibility.

We claim that $|C_L|=O(1)$. For $m\ge2$ this follows from
$|C_L|\le\tr C_L\le C(1+\Lambda d)$ by \eqref{eq:collar} with $P=I/N$,
since $\Lambda d\le Ca\sigma$. For $m=1$, $r=0$ and
$Q_b=\tr h'/N$ in the notation of \eqref{eq:bdblocks}.
At the origin $Q_b=v_0a$, and $|D_T\sqrt{Q_b}|\le C\sqrt \Lambda$ by
\eqref{eq:bdgap}. The nearest boundary point is at distance $O(\ell)$
from the origin. Hence $Q_b=O(a)$ there, since $\Lambda\ell^2=a$.
By \eqref{eq:collar} and \eqref{eq:transport},
$\tr C_L\le C(Q_b+\Lambda d)=O(a)$. Now \eqref{eq:compression} gives
$|C_L|^2\le CH\tr C_L\le C_{R,T}\Lambda a=O(1)$.
Thus in all cases $h\geq -C_{R,T}I$.
Projecting the normals to the level surfaces of $t$ and $d$ onto the graph and normalizing, we see that
their conormals differ by $O(\ell)$. Since $\Lambda\ell^2=a$, the Cauchy
inequality for $h+C_{R,T}I$ gives a uniform bound also for the
restriction of $h$ to the level surfaces of $t$. By
\eqref{eq:frame} we have
\begin{equation}\label{eq:crude}
 |A_u|=O(1),\qquad |\mathbf{u}|=O(\sqrt \Lambda),\qquad
 -C_{R,T}I\leq D^2u\leq C\Lambda I.
\end{equation}

Denote the original distance in the new coordinates by $d_0(Y,t,z)$.
The tangent space to the level surface of $d$ on the graph projects
onto the span of the vectors $\epsilon_i+\eta_i\epsilon_t$, which equal $\tau_i$ on the boundary. Here
\[
 \eta=-\frac{(d_0)_Y+(d_0)_z p_Y}{(d_0)_t+(d_0)_z u_t}
     =K_0Y+O(\ell^2).
\]
Indeed, $Dd_0(0)=\epsilon_t$ and $(d_0)_{YY}(0)=-K_0$ by $d_0\circ{\bf F}=0$.
We have $|t|+|u|=O(\ell^2)$. Moreover, $p_Y=D\varphi-u_tD\rho$ on
$t=\rho(Y)$, so integrating $\mathbf{u}$ in $t$ gives $p_Y=O(\ell)$.
Orthonormalizing the lifts of $\epsilon_i+\eta_i \epsilon_t$, we obtain
\begin{equation}\label{eq:leafcomp}
\begin{aligned}
 C_L/v&=A_u+\mathbf{u}\eta^t+\eta \mathbf{u}^t+c_u\eta\eta^t+O(\ell^2),\\
 \mathcal R_L/v&=D^2\tilde\varphi-(u_t-s_0)D^2\rho+O(\ell^2),\\
 Z&=\mathcal R_L+C\Lambda dI-C_L\in\clGa m,
\end{aligned}
\end{equation}
where $\mathcal R_L$ is the matrix representing the linear form
$\mathcal R$ in \eqref{eq:reference}. To see the first equality, note
that the Gram matrix is
$I+\eta\eta^t+(p_Y+u_t\eta)(p_Y+u_t\eta)^t=I+O(\ell^2)$.
For the second one, by \eqref{eq:mixedbound} the tangent plane differs
by $O(d)$ from that of the boundary graph at the nearest base point.
The extended $\mathcal I$ therefore agrees up to $O(d)$
with the boundary second fundamental form in the corresponding frame.
The boundary parameter is $Y+O(d)$. The projection of $D^2\mathbf F$
onto the tangent plane there has scalar product $O(d)$ with $\nu$.
Taking the scalar product of $D^2\mathbf F$ with $\nu$ thus gives
$v(D^2\varphi-u_tD^2\rho)$ up to $O(d+|Y|^2)$ after normalization.
The last assertion follows from \eqref{eq:collar} by duality.

We next estimate $u_t$ on the boundary. Let $s_b(Y)=u_t(Y,\rho(Y))$,
$\gamma_j(x)=(s_b-s_0)/a$ and $z_j(x,\theta)=(u_t-s_0)/a$. Since
$Q:C_L>0$ and $Q:D^2\rho\ge c_*$, by \eqref{eq:leafcomp} we have
\[
 \gamma_j(0)=0,\qquad \gamma_j\le C_R,\qquad
 Q:C_L\le C_Ra(1+\gamma_j^-).
\]
Let $\mathbf{h}$ denote the mixed column of $h$ in the above frame
completed by the interior conormal. The conormal and tangential
components of $\epsilon_t+u_t\epsilon_z$ are $\alpha\ge c_*$ and $O(|Y|)$,
respectively. Differentiating $s_b$, we have
\begin{equation}\label{eq:bottomder}
 vD_Y s_b=\alpha(I+O(|Y|^2))\mathbf{h}+O(|Y|),\qquad
 D_x\gamma_j=D^{-1}D_Ys_b/\sqrt \Lambda.
\end{equation}
Here $I+O(|Y|^2)$ is the square root of the boundary metric.
By Lemma~\ref{lem:block}, $\mathbf{h}^tQ\mathbf{h}\le \Lambda(Q:C_L)$ and
$|\mathbf{h}|\le C\sqrt \Lambda$. Since $|Y|\le R\ell$ and $D^2\geq aI$,
it follows from \eqref{eq:commonQ} that
$|D_x\gamma_j|^2\le C_R(1+\gamma_j^-)$. Integrating the derivative
of $\sqrt{1+C_R-\gamma_j}$ from $0$ to $x$, we get
$|\gamma_j|\le C'_R$. On the boundary
$p_Y=D\tilde\varphi-(s_b-s_0)D\rho$. Using \eqref{eq:boundarygrad} and integrating \eqref{eq:crude} in $t$, we obtain
\begin{equation}\label{eq:prelim}
 |u_t-s_0|=O(a),\qquad |p_Y|=O(a/\sqrt \Lambda).
\end{equation}

By \eqref{eq:frame} the horizontal block is $v A_u+o(a)$ and the
mixed column is $v^2\mathbf{u}+O(|p_Y|^2\sqrt \Lambda+|p_Y|)$. Hence by
Lemma~\ref{lem:block} and the Cauchy inequality,
\[
 \mathbf{u}^tQ\mathbf{u}\le C\Lambda(Q:A_u+o(a)),\qquad
 2|\eta^tQ\mathbf{u}|\le\tfrac12(Q:A_u+o(a))+C\Lambda|\eta|^2 .
\]
Substituting into \eqref{eq:leafcomp} and using $c_u\ge-C_{R,T}$
and the expansion of $\eta$, we have
\begin{equation}\label{eq:tracescale}
 -o(1)\le \frac{Q:A_u}{a}
 \le C\left(1+|z_j|+\sigma+|K_0Y|^2/\ell^2\right)+o(1).
\end{equation}
Since the limit of $Q:D^2\tilde\varphi/a$ is constant, $C$ here
is independent of $R,T$. In particular, $|D^{-1}\mathbf{u}|/\sqrt \Lambda=O(1)$.
By \eqref{eq:flat},
\[
 \Delta_x V_j=\frac{\tr(aD^{-2})}{a}Q:(A_u-D^2\tilde\varphi),\qquad
 (V_j)_\theta=z_j,\qquad (V_j)_{\theta\theta}=c_u/\Lambda.
\]
It follows that $V_j$ and its Laplacian are locally bounded up to
$\theta=q_j(x)$, where $V_j=0$. Since the graphs $q_j$ have locally bounded $C^{1,1}$ norms, the
boundary $W^{2,p}$ estimates for the Laplacian on slightly larger
sets give uniform local bounds for every $1<p<\infty$.
Passing to a subsequence, we have $V_j\to V$
locally in $C^1$ up to the boundary. By \eqref{eq:crude},
$0\le V_{\theta\theta}\le C$, so
$|V_\theta(x,q(x)+\sigma)|\le C_R+C\sigma$ for $|x|\le R$.

We next show that $V$ is independent of $\tilde{x}$. We need only
consider $r>0$.
At each nearby boundary point, by \eqref{eq:blocks}, $C_L,\mathbf{h}$ are
$v_0B,v_0^2\mathbf{u}_0$ in the coordinates centered there, up to an orthogonal
change of frame. Thus by the induction hypothesis we have
\begin{equation}\label{eq:movingind}
 \mathbf{h}\mathbf{h}^t\leq C\varepsilon_j \Lambda(C_L+2t_{r-1}(C_L)I).
\end{equation}
In the original frame of \eqref{eq:leafcomp}, we have
$C_L/v=B+E_j+O(a)$ on the boundary by \eqref{eq:prelim}.
For $i\in A$, restrict $C_R \Lambda^{-1/2}\widehat B\pm E_j$ in
\eqref{eq:freezing} to $F_i=\{1,\ldots,i\}$. Both restrictions
belong to $\clGa2$ and their traces add up to
$O_R((t_{N-i}+a)/\sqrt \Lambda)=o(b_i)$. Hence
\[
 (C_L)_{ii}\le C_R b_i,\qquad
 t_{r-1}(C_L)\le\tr_{F_{n-r}}C_L\le C_R b_{n-r} .
\]

It follows from \eqref{eq:movingind} and \eqref{eq:bottomder} that
$h_{in}=o(\sqrt{\Lambda b_i})$ for $i\in A$ and
$D_{\tilde{x}}\gamma_j=o(1)$. Thus $V_\theta(x,q(\hat{x}))$ is independent of
$\tilde{x}$.

To prove the claim, it suffices to show that $V$ is concave in $\tilde{x}$.
On \eqref{eq:boxes}, $(C_L+Z)/v=B+E_j+O(a)$ and $|\tr_E E_j|=o(t_r)$
by restricting \eqref{eq:freezing} to $E$ and using $a\le t_r$.
Hence $0\le\tr_E Z\le\tr_E(C_L+Z)=O(t_r)$. Restricting $Z$ to the
span of $E$ and any unit vector $y\in A$, we get $y^tZy\ge-\tr_E Z$.
Consequently, putting $D_A=D|_A$, we have
\[
 D_A^{-1}(Z/v)_{AA}D_A^{-1}\geq -C_{R,T}(t_r/b_{n-r})I .
\]
Since $\sqrt \Lambda|D_A^{-1}\eta_A|=O(\sqrt{a/b_{n-r}})$,
$|D^{-1}\mathbf{u}|/\sqrt \Lambda=O(1)$ and $|c_u|\le C\Lambda$, by \eqref{eq:leafcomp}
the left hand side equals $-D^2_{AA}V_j+o(1)$. Letting $j\to\infty$
in the sense of distributions, we obtain the desired concavity.
For fixed $(\hat{x},\theta)$, $V$ is bounded on $\R^r$ by its boundary
value, the boundary value of $V_\theta$ and the bound for
$V_{\theta\theta}$. Hence $V$ is constant in $\tilde{x}$.

Returning to the general case, since $|Y|\le\ell|x|$ and $|V_\theta|\le C_R+C\sigma$, letting
$j\to\infty$ in \eqref{eq:tracescale} yields \eqref{eq:growth}.
For $r>0$ we average over $|\tilde{x}|<1$ to get this estimate and the
local $W^{2,p}$ bounds in $(\hat{x},\theta)$. Thus $V=0$ by
Lemma~\ref{lem:limit}.

By \eqref{eq:crude} and \eqref{eq:prelim}, we can now apply
Lemma~\ref{prop:return}. This gives \eqref{eq:relreturn}.

\end{proof}

\begin{lemma}\label{lem:induction}
Let $m\ge2$. Then \eqref{eq:indmat} holds uniformly on
$\partial\Omega$ for $0\le r\le m-2$.
\end{lemma}

\begin{proof}
For $r=0$, Lemma~\ref{lem:decay}(1) gives $|\mathbf{u}_0|^2=o(\Lambda t_0)$.
Suppose \eqref{eq:indmat} holds for $r-1$ but fails for $r$.
Then along a sequence of boundary points
$\mathbf{u}_0^t(B+2t_r I)^{-1}\mathbf{u}_0\ge c\Lambda$. If $t_r\ge c'b_{n-r}$ on a
subsequence, then $t_{r-1}\le C t_r$ and
$B+2t_{r-1}I\leq C'(B+2t_rI)$, contrary to the induction hypothesis.
Thus $t_r=o(b_{n-r})$. By induction $u_{it}(0)^2=o(\Lambda b_i)$ for
$i\in A$. Applying Lemma~\ref{lem:decay}(1), we obtain
\[
 \mathbf{u}_0^t(B+2t_r I)^{-1}\mathbf{u}_0
 \le\sum_{i\in A} u_{it}(0)^2/b_i+|(\mathbf{u}_0)_E|^2/t_r=o(\Lambda),
\]
again a contradiction. This proves the lemma.
\end{proof}

\begin{proof}[Proof of Theorem~\ref{thm:second}]
If the estimate fails, by \eqref{eq:maximum} we can choose
boundary points with $H\ge c_*\Lambda\to\infty$. Then by
\eqref{eq:blocks}--\eqref{eq:energy}, $\mathcal E\ge c_0\Lambda$.
We prove \eqref{eq:highgoal}. For $m=1$ this follows immediately
from Lemma~\ref{lem:decay}(2) with $r=0$, since \eqref{eq:affine}
is an identity and $\mathbf{u}_0^tP\mathbf{u}_0/\pi=\mathcal E$. Suppose now $m\ge2$.

For $n-m<i\le N$, restricting $B$ and $B-\delta_i^2\epsilon_i\epsilon_i^t$
to the first $i$ axes, we get $0<b_i$ and
$\delta_i^2\le t_{N-i}\le N b_i$. Passing to a subsequence, we
may assume that each $\delta_i^2/b_i$ has a limit.
We consider the following two cases.

\smallskip
\noindent\emph{Case 1.} $\delta_i^2/b_i\to0$ for some $i$.
Take the largest such $i$ and put $r=N-i$. If $r>0$,
$b_i=o(b_{n-r})$ by Lemma~\ref{lem:poly}. Since
$|W|\le t_r\asymp b_i$, \eqref{eq:selected} holds for $r>0$.
Moreover, $\max_{l\in E}\delta_l^2=\delta_i^2=o(t_r)$.
Thus \eqref{eq:affine} follows from \eqref{eq:appair} and
Lemma~\ref{lem:poly}. Applying Lemmas~\ref{lem:induction}
and~\ref{lem:decay}(2), we get \eqref{eq:highgoal}, since
$\mathbf{u}_0^tP\mathbf{u}_0/\pi=\mathcal E$.

\smallskip
\noindent\emph{Case 2.} All the limits are positive.
Let $\alpha=n-m$, $b_*=b_{\alpha+1}$ and $t=t_{m-1}$. If $t\ge c b_*$ on
a subsequence, then $b_\alpha\ge t/\alpha$ and
$\delta_\alpha^2\asymp b_*$ by Lemma~\ref{lem:poly}. Let $\Pi$ be the projection onto the last $m$ axes.
Since $\Pi-c_1I\in\Ga m$ for some $c_1>0$ and
$\sigma_{m-1;l}-\sigma_{m-1;i}=(b_i-b_l)\sigma_{m-2;i,l}(b)\ge0$ for $i>l$, we have
\[
 c_1\sum_l S_m^{ll}[B]\le\sum_{l=\alpha}^N S_m^{ll}[B]\le m\sigma_{m-1;\alpha} .
\]
Hence $\delta_i^2\ge c'\delta_\alpha^2$ for $i\le\alpha$.
Since $t_{m-2}=b_*+t\le N b_*$, taking $r=m-2$ in
Lemma~\ref{lem:induction}, we have $u_{it}(0)^2=o(\Lambda b_i)$ for $i>\alpha$
and $u_{it}(0)^2=o(\Lambda b_*)$ for $i\le\alpha$. This gives \eqref{eq:highgoal}.

It remains to consider $t=o(b_*)$. Take $r=m-1$. Since
$\diag(W,b_*)\in\Ga2$, we have $|W|^2<2 b_* t+t^2=o(b_*^2)$.
Thus \eqref{eq:selected} holds. Let $Q_A=\prod_{i\in A}b_i$.
For distinct $i,l\in E$, expanding in the last $r$ entries gives
$\sigma_{m-1;i}/Q_A=1+o(1)$ and $\sigma_{m-2;i,l}(b)=O(Q_A/b_*)$,
since each omitted factor is at least $b_*$ and each added entry
is $o(b_*)$. As $\delta_i^2\le t$ by compression, we obtain for
the coefficients in \eqref{eq:appolynomial}
\[
 \eta_{il}=\delta_i^2\sigma_{m-2;i,l}(b)/\sigma_{m-1;l}\le Ct/b_*\to0.
\]
Hence \eqref{eq:affine} holds by Lemma~\ref{lem:poly}. Applying
Lemma~\ref{lem:decay}(2) again yields \eqref{eq:highgoal}.
Thus in every case $\mathcal E=o(\Lambda)$, a contradiction.
Consequently $H$ is bounded, and \eqref{eq:main} follows from
$|D^2u|\le CH$.
\end{proof}

\section{Proof of Theorem~\ref{thm:main}}\label{sec:existence}

We first prove the following comparison principle.

\begin{lemma}\label{lem:strict}
Let $a,b\in C^{1,1}(\overline\Omega)$ be admissible and $f_u\ge0$.
Suppose $G[a]\ge f(x,a)$ and $G[b]\le f(x,b)$ almost everywhere
in $\Omega$. If $a\le b$ on $\partial\Omega$, then $a\le b$ in $\Omega$.
\end{lemma}

\begin{proof}
Let $q=e^{B|x|^2}$ and $a_t=a+t(q-2\max_{\overline\Omega}q)$.
For $B$ large and $0<t\le t_0(B)$, we claim
\begin{equation}\label{eq:strict}
 A[a_t]\in\Ga k,\qquad G[a_t]^{1/k}\ge G[a]^{1/k}+ct
                   \quad\text{a.e. in }\Omega .
\end{equation}
We take $t_0\|q\|_{C^2}\le1$. For bounded $p,r$
with $A=v\gamma r\gamma\in\Ga k$, we have
\[
 |G^i X_i|\le C\{\sigma_{k-1} G^{ij}X_iX_j\}^{1/2} .
\]
Indeed, for any unit vector $e$, $A-see^t$ belongs to $\Ga k$ for
$0\le s<G/(e^t(\sigma_k^{ij})e)$, since $\sigma_k(A-see^t)=G-se^t(\sigma_k^{ij})e$.
Taking the trace gives $G\le(\tr A)e^t(\sigma_k^{ij})e$. Hence
$(G^{ij})\ge cGI$ and $G\le C\sigma_{k-1}$. The assertion follows from
$G^i=-v^2(kGp_i+2G^{ij}r_{jl}p_l)$ in \eqref{eq:lin}.

Fix a point of twice differentiability of $a$ with $A[a]\in\clGa k$.
Put $G_t=G(D^2a_t+\eta I,Da_t)$, $0<\eta<1$. As long as the matrix
in $\sigma_k$ belongs to $\Ga k$, we obtain
\[
 \frac{dG_t}{dt}\ge 2Bq\big\{\sum_i G^{ii}+2B G^{ij}x_i x_j
                   -C(\sigma_{k-1} G^{ij}x_i x_j)^{1/2}\big\}
           \ge cBq\sigma_{k-1}\ge c G_t^{1-1/k}
\]
by \eqref{eq:gtrace}, \eqref{eq:newton} and Young's inequality, with $C$ independent of
$B,\eta$. Thus the matrix, initially in $\Ga k$, cannot reach
$\partial\Ga k$. Integrating and letting $\eta\to0$ gives \eqref{eq:strict}.

If $\max(a-b)>0$, fix $t>0$ small with $\max(a_t-b)>0$.
For small $p$, $a_t-b-p\cdot x$ attains its maximum in $\Omega$ where
$a_t>b$. Since $D(a_t-b)$ is Lipschitz, it maps the exceptional null
set to a null set. Thus we may choose $p\to0$ so that both Hessians
exist and the inequalities hold at these points. By $Da_t=Db+p$,
$D^2a_t\le D^2b$ and ellipticity,
\[
 f(x,b)+(ct)^k\le G[a_t]\le G(D^2b,Db+p)
                  \le f(x,b)+C|p|,
\]
a contradiction. Here we have used $a\ge a_t>b$ and $f_u\ge0$.
\end{proof}

\begin{proof}[Proof of Theorem~\ref{thm:main}]
Extend $\varphi$ as a $C^{3,1}$ function to a neighborhood of $\overline\Omega$. In view of the bound $|u|\le\mu$
obtained below, we may replace ${\tilde f}(x,z)$ by ${\tilde f}(x,\chi(z))$, where $\chi$ is smooth,
nondecreasing, $\chi(z)=z$ for $|z|\le\mu+1$ and $|\chi|\le\mu+2$.

Let $\epsilon=\epsilon_j\downarrow0$ and $\Omega^\epsilon=\{d*\rho_{\epsilon^2}>2\epsilon^2\}$,
where $d$ is extended as the signed distance and $\rho_r$ is a standard
mollifier of radius $r$. Then $\Omega^\epsilon\Subset\Omega$,
$d\le3\epsilon^2$ on $\partial\Omega^\epsilon$ and $\partial\Omega^\epsilon\to\partial\Omega$
in $C^3$ with uniformly bounded $C^{3,1}$ norms. Choose smooth $\varphi_\epsilon$
with $\|\varphi_\epsilon\|_{C^{3,1}}\le C$ and $\|\varphi_\epsilon-\varphi\|_{C^2}\le \epsilon^2$.

Apply \eqref{eq:strict} to $a=\underline u$. By mollifying $a_{\epsilon}$
in $x$ and ${\tilde f}$ in $(x,z)$ at sufficiently small radii and adding a
small positive constant to the latter, we obtain smooth functions
$\underline u_\epsilon$ and ${\tilde f}_\epsilon>0$ on $\overline\Omega^\epsilon$ and
$\overline\Omega^\epsilon\times\R$, respectively, satisfying
\begin{equation}\label{eq:smoothsub}
 A[\underline u_\epsilon]\in\Ga k,\quad G[\underline u_\epsilon]> f_\epsilon(x,\underline u_\epsilon),\quad
 f_\epsilon={\tilde f}_\epsilon^{k-1},\quad ({\tilde f}_\epsilon)_u\ge0,\quad
 \underline u_\epsilon\le\varphi_\epsilon\ \text{on }\partial\Omega^\epsilon .
\end{equation}
Indeed, for fixed $\epsilon$, by \eqref{eq:strict} the matrices $A[a_{\epsilon}]$
lie almost everywhere in a compact subset of $\Ga k$. In each ball of
convolution we may replace $Da_{\epsilon}$ in $G$ by its average with an
arbitrarily small error, since $D^2a_{\epsilon}$ is bounded. The first two
assertions follow from the convexity of $\Ga k$, the concavity of
$\sigma_k^{1/k}$ and $f_u\ge0$, choosing the errors smaller than
$c\epsilon/2$ in \eqref{eq:strict}. The last follows from
$a_{\epsilon}\le\underline u-\epsilon$ and $|\underline u-\varphi|\le Cd$.
We have $\underline u_\epsilon\to\underline u$ in $C^1(\overline\Omega^\epsilon)$ and
${\tilde f}_\epsilon\to {\tilde f}$ uniformly on bounded strips, with uniformly bounded
$C^{1,1}$ norms.

For $0\le\lambda\le1$, consider the Dirichlet problem
\begin{equation}\label{eq:continuity}
 \begin{cases}
 G[u]=(1-\lambda)G[\underline u_\epsilon]+\lambda f_\epsilon(x,u)=:P_\lambda(x,u)
                                      &\text{in }\Omega^\epsilon,\\
 u=(1-\lambda)\underline u_\epsilon+\lambda\varphi_\epsilon=:\varphi^\lambda
                                      &\text{on }\partial\Omega^\epsilon .
 \end{cases}
\end{equation}
Since $\partial\Omega^\epsilon\to\partial\Omega$ in $C^2$ and
$D_T\varphi^\lambda\to D_T\varphi$ uniformly for $0\le\lambda\le1$
on the corresponding boundaries, Proposition~\ref{prop:cone} gives
\eqref{eq:cone} with $\theta_b/2$ for all $\lambda$ and small $\epsilon$.
By \eqref{eq:smoothsub}, Lemma~\ref{lem:strict} and the maximum
principle, any smooth admissible solution satisfies
\[
       \underline u_\epsilon\le u\le\max_{\partial\Omega^\epsilon}\varphi^\lambda .
\]

Apply the first assertion of Lemma~\ref{lem:etabarrier} to
$\varphi^\lambda$, with $L>\sup_{\Omega^\epsilon}P_\lambda(x,\varphi^\lambda(x))$ and
$A>2+\sup|D(\varphi^\lambda-\underline u_\epsilon)|$ as the coefficient of $-d_\epsilon$, where
$d_\epsilon$ is the distance to $\partial\Omega^\epsilon$. The constants are uniform
for small $\epsilon$ and all $\lambda$. Since $\varphi^\lambda-\underline u_\epsilon=o(1)$ on
$\partial\Omega^\epsilon$, the barrier $b=\varphi^\lambda-Ad_\epsilon+Jd_\epsilon^2$
satisfies $b\le \underline u_\epsilon$ on $\{d_\epsilon=\delta\}$ for $2J\delta\le1$.
As $b\le\varphi^\lambda$ and $(P_\lambda)_u\ge0$, comparison gives
$u\ge b$ in the collar. Taking $\max\{\underline u_\epsilon,b\}$ there and $\underline u_\epsilon$
elsewhere gives the Lipschitz lower barrier in Theorem~\ref{thm:gradient}.

For fixed $\epsilon$, the problem \eqref{eq:continuity} has a solution $\underline u_\epsilon$
at $\lambda=0$. Since $(P_\lambda)_u\ge0$, the linearized Dirichlet
operator is invertible and openness follows from the implicit function
theorem. For fixed $\epsilon$, on each bounded strip $P_\lambda$ has a positive
lower bound and
$\|P_\lambda^{1/(k-1)}\|_{C^{1,1}}+\|\varphi^\lambda\|_{C^{3,1}}\le C_\epsilon$.
By Theorems~\ref{thm:gradient} and~\ref{thm:second}, we have a $C^2$ estimate independent of
$\lambda$. Thus $A[u]$ stays in a compact subset of $\Ga k$.
Taking the $k$th root in \eqref{eq:continuity}, we obtain a uniformly
elliptic equation concave in $D^2u$. The global $C^{2,\alpha}$ estimate
\cite[Theorem~17.26$'$]{GT} and the Schauder estimates give closedness.
Thus there is a smooth admissible solution $u_\epsilon$ for $\lambda=1$.

At $\lambda=1$, we choose $A,J,\delta$ anew using only the data in
Theorem~\ref{thm:main}, since $\varphi^\lambda=\varphi_\epsilon$, $P_\lambda=f_\epsilon$
and $\|\underline u_\epsilon-\underline u\|_{C^1}=o(1)$. Applying
Theorems~\ref{thm:gradient} and~\ref{thm:second} again, we get
$\|u_\epsilon\|_{C^2(\overline\Omega^\epsilon)}\le C$ independently of $\epsilon$. Using the normal coordinates near the boundary
to identify $\overline\Omega^\epsilon$ with $\overline\Omega$, we may assume
that $u_\epsilon$ converges in $C^1$ to a function
$u\in C^{1,1}(\overline\Omega)$ satisfying $u=\varphi$ on $\partial\Omega$
and \eqref{eq:existbound}.

Finally, put $Z_\epsilon=Du_\epsilon/\sqrt{1+|Du_\epsilon|^2}$. By \eqref{eq:shape},
$DZ_\epsilon$ is similar to $A[u_\epsilon]$. Since $Z_\epsilon$ converges locally uniformly
to $Z=Du/\sqrt{1+|Du|^2}$ and $|DZ_\epsilon|\le C$, all minors of $DZ_\epsilon$
converge to the corresponding minors of $DZ$ in the weak-$*$ topology
of $L^\infty_{\rm loc}$. This follows by induction on their order, expanding
each determinant along the first row and integrating by parts, since
the row of cofactors is divergence free. Summing the principal minors,
we obtain
$\sigma_l(A[u])\ge0$ for $1\le l\le k$ and $G[u]=f(x,u)$ almost
everywhere. Uniqueness follows from Lemma~\ref{lem:strict}. This
completes the proof of Theorem~\ref{thm:main}.
\end{proof}

\Needspace{10\baselineskip}
\section{An example}\label{sec:example}

In Theorem~\ref{thm:second} one cannot replace \eqref{eq:cone} by
uniform $(k-1)$-convexity of $\Omega$ for general boundary values.

\begin{example}\label{ex:boundary}
For each $2\le k<n$ there exist a smooth bounded uniformly
$(k-1)$-convex domain $\Omega$ and smooth strictly admissible
solutions $u_\epsilon$ of \eqref{eq:pde} with $f=f_\epsilon(x)$
and $\varphi=\varphi_\epsilon$ such that
\[
 f_\epsilon\ge c>0,\qquad
 \|u_\epsilon\|_{C^1(\overline\Omega)}
 +\|\varphi_\epsilon\|_{C^{3,1}(\partial\Omega)}
 +\|f_\epsilon^{1/(k-1)}\|_{C^{1,1}(\overline\Omega)}\le C,
\]
but $(u_\epsilon)_{\nu_\Omega\nu_\Omega}(0)\to+\infty$ at a fixed
point $0\in\partial\Omega$ as $\epsilon\to0$.
\end{example}

The domain is fixed, while the right hand sides and the boundary
values vary. Since we may take $\underline u_\epsilon=u_\epsilon$
in \eqref{eq:sub}, the Lipschitz norms of the subsolutions are
uniformly bounded as well.

\begin{proof}
Write $x=(y,t)\in\R^N\times\R$ with $N=n-1$. Put $m=k-1$,
$q=(N-m)/m$, $a=q(1-1/(2(N-1)))$ and
\[
 K_0=\diag(-a,1,\ldots,1),\qquad B=\diag(-q,1,\ldots,1).
\]
Since $\sigma_j(K_0)=\binom{N-1}{j-1}((N-j)/j-a)$, we have
$K_0\in\Ga m$, $\sigma_k(K_0)<0$, $B\in\partial\Ga m$ and
$\sigma_j(B)>0$ for $1\le j<m$.
Let $Y_0=\sqrt3\,e_2$ and $\gamma_0=\gamma(Y_0)$. Then
$\gamma_0=\diag(1,1/2,1,\ldots,1)$. Since
\[
 P=\frac{D\sigma_m(B)}{\tr D\sigma_m(B)}
  =\frac1N\diag\left(m,\frac{N-m}{N-1},\ldots,\frac{N-m}{N-1}\right)
  \in\Gamma_m^*,
\]
we obtain
\begin{equation}\label{eq:expair}
 P:\gamma_0K_0\gamma_0=-\frac{N-m}{4N(N-1)}<0 .
\end{equation}

Put $\rho(y)=y^tK_0y/2$, $r=t-\rho(y)$ and $u(y,t)=U(y,r)$.
In the parametrization $(y,\rho(y)+r,U(y,r))$ the second fundamental
form of the graph is
\[
 v\begin{pmatrix}D_y^2U-U_rK_0&D_yU_r\\
                  (D_yU_r)^t&U_{rr}\end{pmatrix},\qquad
 v=(1+|D_yU-U_rD\rho|^2+U_r^2)^{-1/2}.
\]
Let $g=I+D\rho D\rho^t+D_yU(D_yU)^t$. Orthonormalizing first
the $y$-directions by $g^{-1/2}$ and then the last vector, we
obtain the blocks $h',\mathbf h,c_h$ of \eqref{eq:bdblocks}, with
\[
 h'=vg^{-1/2}(D_y^2U-U_rK_0)g^{-1/2},\qquad
 c_h=\lambda U_{rr}+c_1 .
\]
Here $\lambda>0$ depends only on $y,DU$, and $\mathbf h,c_1$ depend
only on $y,DU,D_y^2U,D_yU_r$. These functions are analytic in their arguments.

Let $\varphi(y)=Y_0\cdot y+y^t\gamma_0^{-1}B\gamma_0^{-1}y$
and denote by $C(y,s)$ the above expression for $h'$ with
$U(y,0)=\varphi(y)$ and $U_r(y,0)=s$. Then $C(0,0)=B$ and
by \eqref{eq:expair},
\[
 \partial_s\sigma_m(C)(0,0)=-\tfrac12D\sigma_m(B):\gamma_0K_0\gamma_0>0.
\]
Hence there is an analytic function $s(y)$ near zero with $s(0)=0$
such that
\[
 C_0(y)=C(y,s(y))\in\partial\Ga m,\qquad
 \alpha(y)=\partial_s\sigma_m(C)(y,s(y))>0 .
\]

For $r>0$ we seek $U$ of the form
\begin{equation}\label{eq:exgraph}
 U=\varphi+s(y)r+A_0r^{3/2}+A_1(y)r^2+A_3(y)r^3
\end{equation}
with $A_0$ constant and $A_1,A_3$ analytic, so that
$f=\sigma_k(h)$ is positive and $C^2$ up to $r=0$.
Put $\tau=\sqrt r$. Since $U_r=s+\tfrac32 A_0\tau+O(\tau^2)$
and $h'=C(y,U_r)+O(\tau^2)$, we have
\[
 \sigma_m(h')=\tfrac32\alpha A_0\tau+O(\tau^2),\qquad
 \mathbf h=\mathbf h_0+O(\tau),\qquad
 c_h=\frac{3\lambda_0 A_0}{4\tau}+O(1),
\]
where $\mathbf h_0,\lambda_0$ are the values of $\mathbf h,\lambda$
at $r=0$ and are independent of $A_0,A_1,A_3$.
Expanding as in \eqref{eq:apborder}, we see that $f$ is analytic
in $(y,\tau)$, since the factor $\sigma_m(h')$ cancels the pole of
$c_h$. Its constant term in $\tau$ is
\[
 \tfrac98\lambda_0\alpha A_0^2+\sigma_k(C_0)
      -\mathbf h_0^tD\sigma_m(C_0)\mathbf h_0 .
\]
Choose $A_0>0$ so large that this expression exceeds one near zero.
For $1\le j\le m$ we have
$\sigma_j(h)=c_h\sigma_{j-1}(C_0)+O(1)>0$ for small $r>0$.
Hence $u$ is strictly admissible there.

It remains to eliminate the terms of order $\tau$ and $\tau^3$ in
$f$. Denote by $\delta$ the change upon adding $b(y)\tau^{j+3}$
to $U$, $j=1,3$. Differentiating in $r$, we obtain
\[
 \delta\sigma_m(h')=\tfrac{j+3}2\alpha b\tau^{j+1}+O(\tau^{j+2}),
 \qquad
 \delta c_h=\tfrac{(j+1)(j+3)}4\lambda_0 b\tau^{j-1}+O(\tau^j).
\]
Since $\delta h'$ and $\delta\mathbf h$ are $O(\tau^{j+1})$,
only $c_h\sigma_m(h')$ contributes to $\delta f$ at order $\tau^j$.
Hence
\[
 \delta f=\tfrac38\lambda_0\alpha A_0(j+2)(j+3)b\tau^j+O(\tau^{j+1}).
\]
As $\lambda_0\alpha A_0>0$, we can choose $A_1$ and then $A_3$
to cancel the two odd coefficients. Thus
\[
 f=f_0(y)+f_2(y)r+f_4(y)r^2+r^{5/2}R(y,\sqrt r)
\]
with $R$ analytic. Extending the last term by zero for $r\le0$
gives a positive $C^2$ extension of $f$ near zero.

To obtain a fixed domain, let $\Omega$ be the component of
$\{F<0\}$ containing the segment $y=0$, $0<t<1/M$, where
\[
 F(y,t)=\rho(y)-t+M(|y|^4+t^2).
\]
Since $F\le0$ implies $|t|+|y|^2\le C/M$, we can take $M$ so large
that $\overline\Omega$ lies in the above neighborhood. On $F=0$ we have
$y\cdot D_yF+2tF_t=2M(|y|^4+t^2)$, while $F_t(0)=-1$.
Thus $\partial\Omega$ is smooth. Since
$D^2F\geq \diag(K_0,2M)\in\Ga k$, its tangential restriction
divided by $|DF|$ belongs to $\Ga m$. Hence $\Omega$ is uniformly
$m$-convex.

Put $u_\epsilon(x)=u(x+\epsilon^2e_n)$,
$f_\epsilon(x)=f(x+\epsilon^2e_n)$ and
$\varphi_\epsilon=u_\epsilon|_{\partial\Omega}$. Since
$r\ge M(|y|^4+t^2)$ on $\overline\Omega$, the translated graphs are
smooth and strictly admissible for all sufficiently small $\epsilon>0$.
The bounds for $Du$ and the positive $C^2$ extension of $f$ give
the required estimates except for that of $\varphi_\epsilon$ near zero.
Write $t=\psi(y)$ on
$\partial\Omega$ there. As $\psi(0)=0$ and $D\psi(0)=0$,
\[
 w=\epsilon^2+\psi(y)-\rho(y)
   =\epsilon^2+M(|y|^4+\psi(y)^2),\qquad
 |D^iw|\le Cw^{1-i/4},\quad 1\le i\le4 .
\]
Hence
$|D^i w^{3/2}|\le Cw^{3/2-i/4}$ for $1\le i\le4$.
Substituting $r=w$ in \eqref{eq:exgraph} gives the desired bound
for $\varphi_\epsilon$. Finally $\nu_\Omega(0)=e_n$ and
\[
 (u_\epsilon)_{tt}(0)=\frac{3A_0}{4\epsilon}+O(1).
\]
At zero we have $K=K_0$ and $D_T\varphi_\epsilon\to Y_0$. Thus
$P:K_{\varphi_\epsilon}(0)<0$ for small $\epsilon$ by \eqref{eq:expair},
so that \eqref{eq:cone} fails.
\end{proof}

\appendix
\section{Some inequalities for the elementary symmetric functions}\label{sec:matrix}

In this appendix we give some inequalities used in estimating
the mixed and double normal derivatives. Let $2\le k<n$, $m=k-1$, $N=n-1$
and $E=\mu^\perp$. With respect to an orthonormal frame
$\{e_1,\ldots,e_N,e_n\}$ with $e_n=\mu$, we write
\[
\begin{gathered}
 h=\begin{pmatrix}C&\mathbf{h}\\ \mathbf{h}^t&c\end{pmatrix}\in\Ga k,\quad
 H=\tr h,\quad f=\sigma_k(h),\\
 \sigma_k^{ij}=\partial\sigma_k(h)/\partial h_{ij},\quad
 \delta=f/\sigma_{k-1}(h) .
\end{gathered}
\]
Since $h\in\Ga k$, we have $C\in\Ga m$. Put $p=\sigma_m(C)$,
$S=(\sigma_m^{ij}(C))$ and $q=\sigma_{m+1}(C)$. Then
\eqref{eq:apborder} reads $f=cp+q-\mathbf h^tS\mathbf h$.
Let $P\in\Gamma_m^*(E)$, $\tr P=1$ and $Q=P:C$.
In particular, $P\geq 0$ and $Q>0$. Unless otherwise stated, the
constants below depend only on $n$ and $k$.

\begin{lemma}\label{lem:block}
We have
\begin{equation}\label{eq:apmixed}
 C-\mathbf{h}\mathbf{h}^t/H\in\Ga m,\qquad P\leq (Q/p)S,\qquad
 \mathbf{h}^tP\mathbf{h}\le \min\{HQ,\,Q(c+(N-m)Q)\}.
\end{equation}
\end{lemma}

\begin{proof}
For $1\le j\le m$, we get
\[
 H\sigma_j(C-\mathbf{h}\mathbf{h}^t/H)=
 \sigma_{j+1}(h)+(\tr C)\sigma_j(C)-\sigma_{j+1}(C)>0
\]
by the Newton--Maclaurin inequality if $\sigma_{j+1}(C)>0$.
If $\sigma_{j+1}(C)\le0$, the inequality is immediate. This proves
the first assertion and hence $\mathbf{h}^tP\mathbf{h}\le HQ$.

For any nonzero $x\in E$, $\sigma_m(C-txx^t)=p-tx^tSx$. Since
$C\in\Ga m$, letting $t$ increase to $p/(x^tSx)$, we obtain
\[
 C-\frac p{x^tSx}xx^t\in\clGa m,\qquad p\,x^tPx\le Q\,x^tSx .
\]
In particular $\mathbf{h}^tP\mathbf{h}\le Q(c+q/p-f/p)$ by \eqref{eq:apborder}.
If $q>0$, Newton's inequality gives $q/p\le m(N-m)p/((m+1)\tr S)$.
All roots of $\sigma_m(C-tI)=0$ are positive and the sum of their
reciprocals is $\tr S/p$. Thus $C-(p/\tr S)I\in\clGa m$, which
implies $p/\tr S\le Q$. This proves \eqref{eq:apmixed}.
\end{proof}

For any symmetric matrix $W$, let
\[
 \cD_h(W)=-\sigma_k^{ij,pq}W_{ij}W_{pq}+\frac{k-1}{kf}(\sigma_k^{ij}W_{ij})^2,\qquad
 V=W-\frac{\tr W}{H}h .
\]
We denote the associated bilinear form by $\cD_h(W,Z)$. By the
hyperbolicity of $\sigma_k$, we may write
$\sigma_k(h+tW)=f\prod_{i=1}^k(1+t\eta_i)$ with $\eta_i$ real.
Differentiating twice and using homogeneity, we get
\begin{equation}\label{eq:variance}
 \cD_h(W)=\cD_h(V)=f\sum_i(\eta_i-\bar\eta)^2,\qquad
 \bar\eta=k^{-1}\sum_i\eta_i .
\end{equation}

By the Codazzi equation, we can apply the following lemma to the
normal derivative of the tangential part of $h$.

\begin{lemma}\label{lem:normal}
Suppose $P=\diag(p_1,\ldots,p_N)$ and $\widehat P=\diag(P,0)$.
For symmetric matrices $W_1,\ldots,W_N$, let $q_i=\widehat P:W_i$
and $\cD_P=\sum_i p_i\cD_h(W_i)$. Then we have
\begin{equation}\label{eq:apnormal}
 \left|\sum_i p_i(W_i)_{i\mu}\right|^2
 \le C_{n,k}\left(\delta^{2-k}\cD_P+
                \frac H Q\sum_i p_i q_i^2\right).
\end{equation}
\end{lemma}

\begin{proof}
By restriction to $E$, $\widehat P\in\Gamma_k^*$. We first prove
\begin{equation}\label{eq:dualdef}
 |V|^2+\frac H Q(\widehat P:V)^2\le C_{n,k}\delta^{2-k}\cD_h(W).
\end{equation}
When $k=2$, $\widehat P=(I-\mu\mu^t)/N$. By $\tr V=0$, we have
\[
 \cD_h(W)=|V|^2+\frac{(h:V)^2}{2f},\qquad
 |h-H\mu\mu^t|^2+2f=2NHQ .
\]
Applying the Cauchy inequality to
$NH(\widehat P:V)=(h-H\mu\mu^t):V-h:V$, we obtain \eqref{eq:dualdef}.

Suppose now $k\ge3$. Taking traces in
$W-(\min_i\eta_i)h,(\max_i\eta_i)h-W\in\clGa k$, we see that
$\min_i\eta_i\le t_0:=\tr W/H\le\max_i\eta_i$. Let
$u=\max_i|\eta_i-t_0|$. It follows from \eqref{eq:variance} that
\[
 u^2\le4\cD_h(W)/f,\qquad uh\pm V\in\clGa k .
\]
Adding the two inequalities $\sigma_2(uh\pm V)\ge0$ and using
$\sigma_{k-1}(h)^{k-2}\ge c_{n,k}\sigma_2(h)f^{k-3}$, we get
\[
 |V|^2\le 2u^2\sigma_2(h)\le C_{n,k}\delta^{2-k}\cD_h(W).
\]

To estimate $\widehat P:V$, choose the last axis along an eigenvector
for the largest eigenvalue $\lambda$ of $h$. Write
\[
 h=\diag(B,\lambda),\qquad
 V=\begin{pmatrix}D&z\\z^t&-\tr D\end{pmatrix},\qquad
 \widehat P=\begin{pmatrix}P_0&y\\y^t&d\end{pmatrix},\qquad L=\tr B .
\]
Since $\lambda\ge H/n$ and $B\in\Ga2$, we have $|B|\le L$ and
$f\ge c_{n,k}\delta^{k-2}\sigma_2(h)\ge c'_{n,k}\delta^{k-2}HL$.
If $Q\le L$, then $|\widehat P:V|\le uQ$ by duality, and
\eqref{eq:dualdef} follows. If $Q>L$, we have $|y|^2\le d$ and
$\lambda d=Q-P_0:B\le 2Q$. Moreover, $uB\pm D\in\clGa2$ implies
$2|D|\le |uB+D|+|uB-D|\le 2uL$. Thus
\[
 |\widehat P:V|^2\le C_{n,k}(|D|^2+d|z|^2)
 \le C_{n,k}\frac QH\delta^{2-k}\cD_h(W).
\]

In the original frame let $W_i=a_i h+V_i$ with
$\tr V_i=0$. By the Cauchy inequality,
\[
 \left|\sum_i p_i(W_i)_{i\mu}\right|^2
 \le 2(\mathbf{h}^tP\mathbf{h})\sum_i p_i a_i^2+2\sum_i p_i|V_i|^2 .
\]
Substituting $a_i=(q_i-\widehat P:V_i)/Q$ into the above inequality
and using \eqref{eq:apmixed} and \eqref{eq:dualdef}, we get
\eqref{eq:apnormal}.
\end{proof}

\begin{lemma}\label{lem:moment}
For any symmetric matrix $W$ and $V=W-(\tr W/H)h$, we have
\begin{equation}\label{eq:apnewton}
 \tr((\sigma_k^{ij})V^2)\le C_{n,k}H\cD_h(W),\qquad
 (\sigma_k^{ij}V_{ij})^2\le k(k-1)f\cD_h(W).
\end{equation}
\end{lemma}

\begin{proof}
Let $\mathcal D=\cD_h(V)=\cD_h(W)$ and write
$\sigma_k(h+tV)/f=\prod_i(1+t\rho_i)$. As in the proof of
Lemma~\ref{lem:normal}, $\min_i\rho_i\le0\le\max_i\rho_i$ since
$\tr V=0$. Omitting one term of opposite sign to the sum, or a zero term, gives
$(\sum_i\rho_i)^2\le(k-1)\sum_i\rho_i^2$. By \eqref{eq:variance},
\[
 -(\log f)''=\sum_i\rho_i^2\le k\mathcal D/f,\qquad
 (\sigma_k^{ij}V_{ij})^2=f^2\Big(\sum_i\rho_i\Big)^2\le k(k-1)f\mathcal D ,
\]
where primes denote differentiation along $h+tV$ at $t=0$.
We prove the first inequality by induction on the dimension with
$k$ fixed. For $n=k$, $h>0$ and $(\sigma_k^{ij})=fh^{-1}$. Hence
\[
 \tr((\sigma_k^{ij})V^2)\le Hf\tr(h^{-1}Vh^{-1}V)=-Hf(\log f)''\le kH\mathcal D .
\]
Suppose $n>k$. Diagonalize $h$ and first take $V=\diag(v_i)$.
Put $e=(1,\ldots,1)^t/\sqrt n$ and let the columns of $P$ be an
orthonormal basis of $e^\perp$. Set
\[
\begin{gathered}
 X=P^thP,\quad Y=P^tVP,\quad a=P^the,\quad b=P^tVe,\\
 S=(\sigma_k^{ij}(X)),\quad \alpha=(n-k)/n.
\end{gathered}
\]
For diagonal $L$, expansion of the principal minors gives
$\sigma_j(P^tLP)=(1-j/n)\sigma_j(L)$. Thus $X\in\Ga k$,
$\tr Y=0$ and $\cD_X(Y)=\alpha\mathcal D$. Differentiating in the
direction $V^2$ and applying the induction hypothesis, we have
\[
 \alpha\tr((\sigma_k^{ij})V^2)=\tr(SY^2)+b^tSb,\qquad
 \tr(SY^2)\le CH\mathcal D .
\]

Suppose the desired inequality fails. By homogeneity take a sequence
with $H=1$, $\alpha\tr((\sigma_k^{ij})V^2)=1$ and $\mathcal D\to0$. Then
$YS^{1/2}\to0$ and $z=S^{1/2}b$ tends, on a subsequence, to a unit
vector $z_0$. Since $hV=Vh$ and $e^tVe=0$,
$(X-I/n)b=Ya$. As $SX=XS$ and $|a|\le1$, we have
$(X-I/n)z\to0$. On the other hand
\[
             VPS^{1/2}=PYS^{1/2}+ez^t\longrightarrow ez_0^t .
\]
As $V$ is diagonal, $v_i(PS^{1/2})_{i\cdot}\to z_0^t/\sqrt n$
for each $i$. Thus every limit of $PS^{1/2}/\sqrt{\tr S}$ is of
the form $\omega z_0^t$ with $|\omega|=1$. Taking the Gram matrix gives $S/\tr S\to z_0z_0^t$. Consequently
$k\alpha f/\tr S=\tr(XS)/\tr S\to1/n$.
By the factorization above, $uh\pm V\in\clGa k$ for
$u=\max_i|\rho_i|\le\sqrt{k\mathcal D/f}$. Taking traces and using
$\clGa k\subset\clGa2$ gives $|V|\le u$. Hence
$1=\tr(SP^tV^2P)\le |V|^2\tr S\le C\mathcal D$, a contradiction.

For general $V$, we need only consider the off-diagonal terms.
For $i<j$ denote $a=\sigma_{k-2;i,j}(\lambda)>0$. By Newton's inequality,
$2\sigma_{k-1;i,j}(\lambda)\le a\sigma_{1;i,j}(\lambda)$ for $k\ge3$. Thus the coefficient
of $V_{ij}^2$ in $\tr((\sigma_k^{ij})V^2)$ is $\sigma_{k-1;i}(\lambda)+\sigma_{k-1;j}(\lambda)\le Ha$ for $k\ge3$ (at most $4Ha$ for $k=2$), while in
$\mathcal D$ it is $2a$. There are no other terms involving $V_{ij}$.
This completes the proof.
\end{proof}

Next we estimate the terms involving $h(\sigma_k^{ij})h$. For a nonnegative
symmetric matrix ${\Pi_0}$ on $E$, denote
\[
 \mathcal M=h(\sigma_k^{ij})h,\qquad R_E=\tr \mathcal M_{EE},\qquad R_P=\tr(P\mathcal M_{EE}),
 \qquad R_{\Pi_0}=\tr({\Pi_0}\mathcal M_{EE}).
\]

\begin{lemma}\label{lem:zerodual}
Suppose $h_0\in\partial\Ga k$. Then
$\mathcal M_0=h_0(\sigma_k^{ij}(h_0))h_0\in\Gamma_{n-k}^*$.
\end{lemma}
\begin{proof}
Let $r=n-k$ and $R_0=\tr \mathcal M_0$. As $\mathcal M_0\geq 0$, we need only
consider $R_0>0$. We may also assume $h_0$ is invertible. In fact,
$\lambda_i^2\sigma_{k-1;i}(\lambda)>0$ for some $i$, so
$\sigma_{k-1}(h_0)>0$ and all the lower symmetric functions are
positive. Perturbing the other eigenvalues to be nonzero and solving
$\sigma_k=0$ for $\lambda_i$ gives the required approximation on
$\partial\Ga k$.

Let $B=h_0^{-1}$. By $\sigma_k(h)=\det(h)\sigma_r(h^{-1})$ and
differentiation at $h_0$, we have $\sigma_r(B)=0$ and
$\mathcal M_0=-(\det h_0)(\sigma_r^{ij}(B))$. Hence $\tr (\sigma_r^{ij}(B))\ne0$.
The hyperbolic eigenvalue $\rho$ which vanishes at $B$ is therefore
simple. Since $\rho(B+tI)=t$, we get
\[
 D\rho(B)=(\sigma_r^{ij}(B))/\tr (\sigma_r^{ij}(B))=\mathcal M_0/R_0 .
\]
By \cite[Theorems 2.9 and 2.15]{HL}, the ordered hyperbolic eigenvalues
are increasing in each direction in $\Ga r$. It follows that
$D\rho(B)\in\Gamma_r^*$, proving the lemma.
\end{proof}

To apply Lemma~\ref{lem:zerodual}, we vary only the last
diagonal entry of $h\in\Ga k$. Let
\[
 s=f/p,\qquad h_0=h-s\mu\mu^t,\quad S_0=(\sigma_k^{ij}(h_0)),\quad
 \mathcal M_0=h_0S_0h_0,\qquad R_0=\tr \mathcal M_0.
\]
Then $h_0\in\partial\Ga k$ since $\sigma_k(h-t\mu\mu^t)=f-tp$.
By \eqref{eq:apborder}, $(\sigma_k^{\alpha n})_{\alpha=1}^N=-S\mathbf{h}$ and $\sigma_k^{nn}=p$.
A direct calculation gives
\begin{equation}\label{eq:normalvariation}
\begin{aligned}
 (\sigma_k^{ij})&=S_0+s\diag(S,0),&
 h(\sigma_k^{ij})&=h_0S_0+s\diag(CS,p),\\
 \mathcal M_{EE}&=(\mathcal M_0)_{EE}+sCSC,&
 \mathcal M_{\mu\mu}&=(\mathcal M_0)_{\mu\mu}+cf-sq.
\end{aligned}
\end{equation}
In the last row of $h(\sigma_k^{ij})$, $s\mathbf{h}^tS$ and $-s\mathbf{h}^tS$ cancel.
Thus for $T_k(h)=fI-h(\sigma_k^{ij})$, we have
\[
 T_k(h)\mu=-h_0S_0\mu,\qquad
 d=(hT_k(h)\mu)_E=-(\mathcal M_0\mu)_E
\]
independently of $c$. In particular, $(\mathcal M\mu)_E=f\mathbf{h}-d$.

Let $r=n-k$. Since the rank $m$ projections on $E$ lie uniformly in $\Ga m(E)$, the sum of the smallest $m$ eigenvalues of $P$ has a positive
lower bound. So does its $(r+1)$st largest eigenvalue. For $a\in E$ with $a^tPa>0$, let ${\Pi_0}=P-Paa^tP/(a^tPa)$.
By interlacing, ${\Pi_0}\geq c_{n,k}\Pi$ for some projection $\Pi$ of
rank $r$. Extending $\Pi$ by zero to $\R^n$, we have
$\Pi-c'_{n,k}I\in\Ga r$ for some $c'_{n,k}>0$. It follows from
Lemma~\ref{lem:zerodual} and \eqref{eq:normalvariation} that
\begin{equation}\label{eq:varweight}
 R_0\le C_{n,k}\tr({\Pi_0}(\mathcal M_0)_{EE})\le C_{n,k}R_{\Pi_0}
 \le C_{n,k}R_P\le C_{n,k}R_E .
\end{equation}

\begin{lemma}\label{lem:drift}
For any $X\in\R^n$ we have
\begin{equation}\label{eq:apdrift}
 |h(\sigma_k^{ij})X|\le C_{n,k}\sqrt{R_E X^t(\sigma_k^{ij})X}+f|X| .
\end{equation}
In particular, suppose the gradient of the graph is bounded. Let
$r=D^2u$, $\Pi=I-\nu_d\nu_d^t$ for a unit vector $\nu_d$ in the base
and $\mathcal E_T=\tr(\Pi r(G^{ij})r)$. Then for $y,z\in\R^n$,
\[
 |y^t(G^{ij}) rz|\le C|z|\big(f|y|+\sqrt{\mathcal E_T\,y^t(G^{ij}) y}\big).
\]
Here $C$ depends also on the gradient bound.
\end{lemma}

\begin{proof}
By the Cauchy inequality, we have
\[
 |h_0S_0X|^2\le R_0 X^tS_0X,\qquad
 s^2|CSX_E|^2\le s\tr(CSC)\,sX_E^tSX_E .
\]
Since $S_0\leq (\sigma_k^{ij})$, $s\tr(CSC)\le R_E$ and $sp=f$, we get
\eqref{eq:apdrift} from \eqref{eq:normalvariation} and \eqref{eq:varweight}.

For the graph, take $\mu=\gamma\nu_d/|\gamma\nu_d|$. Recall that
\[
 (G^{ij}) r=\gamma(\sigma_k^{ij})h\gamma^{-1},\qquad
 r(G^{ij}) r=v^{-1}\gamma^{-1}\mathcal M\gamma^{-1}.
\]
The kernel of $\gamma^{-1}\Pi\gamma^{-1}$ is $\R\mu$ and its nonzero
eigenvalues are comparable to one. Thus $\mathcal E_T\asymp R_E$.
Taking $X=\gamma y$ in \eqref{eq:apdrift} and using
$(G^{ij})=v\gamma(\sigma_k^{ij})\gamma$, we obtain the second inequality.
\end{proof}

By Codazzi, the symmetry in the next lemma holds for $W_i=\nabla_i h$.

\begin{lemma}\label{lem:budgets}
Let $K=(\mathcal M\mu)_E$. Then
\begin{equation}\label{eq:apbudget}
\begin{aligned}
 |T_k(h)\mu|^2&\le C_{n,k}\sigma_k^{nn}R_P,\qquad
 f\mathbf{h}^tP\mathbf{h}\le HR_P,\\
 |\mathbf{h}^tPd|+|\tr(PC\mathcal M_{EE})|&\le C_{n,k}HR_P,\qquad
 \mathbf{h}^tPK\ge-C_{n,k}HR_P,\\
 (\mathbf{h}^tP\mathbf{h})\mathcal M_{\mu\mu}+\tr(PC\mathcal M_{EE}C)&\le C_{n,k}H^2R_P .
\end{aligned}
\end{equation}
Suppose $P=\diag(p_i)$ and $W_i$ are symmetric matrices satisfying
$W_i e_j=W_j e_i$, $1\le i,j\le N$. Let $f_i=\sigma_k^{st}(W_i)_{st}$ and
$\cD_P=\sum_i p_i\cD_h(W_i)$. For a linear map $B:E\to\R^n$, define
\[
 F(B)=\sum_i p_i\left(\mu^tW_i(\sigma_k^{st})B e_i-\frac{f_i}k\mu^tB e_i\right).
\]
Then we have
\begin{equation}\label{eq:apcodazzi}
 |F(h|_E)|^2\le C_{n,k}HR_P\cD_P,\qquad
 |F(B)|^2\le C_{n,k}\|B\|^2H\sigma_{k-1}\cD_P .
\end{equation}
Here $h|_E$ denotes the map $x\mapsto hx$ from $E$ to $\R^n$.
\end{lemma}

\begin{proof}
By the Cauchy inequality applied to $h_0$ and \eqref{eq:varweight},
\[
 |T_k(h)\mu|^2\le pR_0,\qquad
 |P^{1/2}d|^2\le R_0\tr(P(\mathcal M_0)_{EE})\le C_{n,k}R_{\Pi_0}R_P .
\]
For any $x\ne0$, taking the trace of $h-fxx^t/(x^t(\sigma_k^{ij})x)\in\clGa k$
gives $(\sigma_k^{ij})\geq (f/H)I$. Hence $HR_P\ge f\tr(P(C^2+\mathbf{h}\mathbf{h}^t))\ge f\mathbf{h}^tP\mathbf{h}$.
The estimates of $\mathbf{h}^tPd$ and $\mathbf{h}^tPK$ follow from $|\mathbf{h}|\le H$ and
$K=f\mathbf{h}-d$. By \eqref{eq:apborder}, $-q=(c-s)p-\mathbf{h}^tS\mathbf{h}\le Hp$. Therefore
$\mathcal M_{\mu\mu}\le R_0+2Hf$, which gives $(\mathbf{h}^tP\mathbf{h})\mathcal M_{\mu\mu}\le C_{n,k}H^2R_P$.
Since $C$ commutes with $S$ and $\|C\|\le H$, we have
\[
 \tr(PC\mathcal M_{EE}C)\le H^2R_0+sH^2\tr(PCSC)\le C_{n,k}H^2R_P .
\]
Combining this with $|\tr(PC\mathcal M_{EE})|^2\le R_P\tr(PC\mathcal M_{EE}C)$, we
get \eqref{eq:apbudget}.

To prove \eqref{eq:apcodazzi}, let $a_i=\tr W_i/H$, $V_i=W_i-a_i h$.
By Lemma~\ref{lem:moment}, $A=\sum_i p_i\tr((\sigma_k^{st})V_i^2)\le C_{n,k}H\cD_P$.
When $a^tPa>0$, take ${\Pi_0}$ as in \eqref{eq:varweight}. Using
$W_i e_j=W_j e_i$, we obtain
\[
 2(a^tPa)R_{\Pi_0}=\sum_{i,j}p_ip_j|a_ihe_j-a_jhe_i|_{\sigma_k}^2
 =\sum_{i,j}p_ip_j|V_je_i-V_ie_j|_{\sigma_k}^2\le4A .
\]
Here $|X|_{\sigma_k}^2=X^t(\sigma_k^{ij})X$. By $\sigma_k^{ij}h_{ij}=kf$, we can write
\[
 F(B)=\sum_i p_i\left(
 \mu^tV_i(\sigma_k^{st})B e_i-a_i\mu^tT_k(h)B e_i-
 \frac{\sigma_k^{st}(V_i)_{st}}{k}\mu^tB e_i\right).
\]
Applying the Cauchy inequality to each term and using
Lemma~\ref{lem:moment}, we have
\begin{align*}
 |F(h|_E)|^2&\le C_{n,k}\{AR_P+(a^tPa)|P^{1/2}d|^2+f(\mathbf{h}^tP\mathbf{h})\cD_P\},\\
 |F(B)|^2&\le C_{n,k}\|B\|^2
        \{\sigma_{k-1} A+(a^tPa)pR_0+f\cD_P\}.
\end{align*}
Since $(a^tPa)R_0\le C_{n,k}A$, $p\le(n-k+1)\sigma_{k-1}$ and $kf\le(n-k+1)H\sigma_{k-1}$,
\eqref{eq:apcodazzi} follows from \eqref{eq:apbudget} and the bound
for $|P^{1/2}d|^2$. If $a^tPa=0$, both middle terms vanish.
\end{proof}

\section{The change of variables and the limiting equation}\label{sec:rigidity}

Consider the change of variables \eqref{eq:natural}.
Let $1\le m<N$, $b=(b_1,\ldots,b_N)\in\Ga m$ and $B=\diag(b_1,\ldots,b_N)$. Denote the standard basis of $\R^N$ by $\epsilon_1,\ldots,\epsilon_N$.
As before put
\[
 p=S_m[B],\quad
 P=\frac{(S_m^{ij}[B])}{\sum_l S_m^{ll}[B]},\quad
 \pi=\frac p{\sum_l S_m^{ll}[B]},\quad J=\pi P^{-1},\quad D=J^{1/2}.
\]
Then $D=\diag(\delta_i)$ with $\delta_i^2=p/\sigma_{m-1;i}(b)$.

\begin{lemma}\label{lem:cuts}
For each $i$, we have $B-\delta_i^2 \epsilon_i\epsilon_i^t$, $B-J/N$, $B-\pi I\in\clGa m$.
In particular, $\pi\le\delta_i^2\le\tr B$.
\end{lemma}
\begin{proof}
For $m=1$ the assertions follow by taking traces. Let $m\ge2$.
As in Lemma~\ref{lem:block}, the first inclusion follows from
$S_m[B-t\epsilon_i\epsilon_i^t]=p-t\sigma_{m-1;i}(b)$ and the last from the lower bound
$\pi$ for the smallest root of $S_m[B-tI]=0$. Averaging the first
over $i$ gives the second. Finally, use $\sigma_{m-1;i}(b)\le\sum_l S_m^{ll}[B]$ and
$\tr(B-\delta_i^2\epsilon_i\epsilon_i^t)\ge0$.
\end{proof}

For $m\ge2$ we now consider the coefficients of $S_m$ after
the change of variables. Denote by $H_I$ the principal submatrix on $I$
and recall the notation $\sigma_{j;I}(b)$ in Section~\ref{sec:prelim}.
By expansion in principal minors,
\begin{equation}\label{eq:appolynomial}
 q_B(H)=\frac{S_m[B+DHD]}p
  =1+\tr H+\sum_{2\le |I|\le m}\eta_I\det H_I,\qquad
 \eta_I=\frac{p^{|I|-1}\sigma_{m-|I|;I}(b)}
                   {\prod_{i\in I}\sigma_{m-1;i}(b)} .
\end{equation}

\begin{lemma}\label{lem:poly}
We have the following estimates.
\begin{enumerate}
\item[(1)] If $2\le|I|\le m$, then $0\le\eta_I\le1$ and
$\eta_I\le C_{N,m}\sum_{\{i,j\}\subset I}\eta_{ij}$.
\item[(2)] Suppose $F\subset\{1,\ldots,N\}$ and
$a=\sum_{i\in F}b_i>0$. Then
\begin{equation}\label{eq:appair}
 \max_{\substack{i,j\in F\\i\ne j}}\eta_{ij}
 \le C_{N,m}\frac{\max_{i\in F}\delta_i^2}{a}
\end{equation}
with the convention that the empty maximum is zero.
If the right hand side tends to zero, $q_B(H)\to1+\tr H_F$ with all
derivatives on bounded sets of matrices supported on $F$. Moreover,
comparable positive eigenvalues have comparable $\delta_i^2$.
\end{enumerate}
\end{lemma}

\begin{proof}
Let $2\le|I|=\ell\le m$ and take $H=t\Pi_I$, where $\Pi_I$ projects
onto the coordinates in $I$.
By hyperbolicity and \eqref{eq:appolynomial},
$q_B(H)=\prod_{i=1}^\ell(1+t\rho_i)$ with $\rho_i\ge0$, $\sum\rho_i=\ell$.
Comparing the coefficients of $t^\ell$ and $t^2$, we have
$0\le\eta_I=\prod_i\rho_i\le1$ and
$\eta_I\le\ell^{\ell-2}\sum_{i<j}\rho_i\rho_j
=\ell^{\ell-2}\sum_{\{i,j\}\subset I}\eta_{ij}$. This proves (1).

To prove (2), we may assume $|F|\ge2$. In the following we omit the argument $b$ in
$\sigma_{m-1;i}$ and $\sigma_{m-2;i,j}$. Then $\eta_{ij}=p\sigma_{m-2;i,j}/(\sigma_{m-1;i}\sigma_{m-1;j})$.
Choose $h\in F$ with $\alpha=b_h=\max_{i\in F}b_i\ge a/|F|$.
For distinct $h,i,j\in F$, we have
\[
 \sigma_{m-1;i}\sigma_{m-2;h,j}-\sigma_{m-1;h}\sigma_{m-2;i,j}
 =(\alpha-b_i)(\sigma_{m-2}^2-\sigma_{m-1}\sigma_{m-3})\ge0
\]
by Newton's inequality. Here $\sigma_l$ on the right denotes $\sigma_{l;h,i,j}(b)$, and $\sigma_j=0$ if $j<0$ or $j$ exceeds
the dimension. Thus $\eta_{ij}\le\eta_{hj}$.

For $j\ne h$ put $\beta=b_j$
and put $U=\sigma_{m-2;h,j}(b)$, $z=\sigma_{m-1;h,j}(b)/U$
and $\omega=\sigma_{m;h,j}(b)/U$. By Newton's inequality, $\omega\le(1-\gamma)z^2$ with
$\gamma=(N-1)/(m(N-m))$. We have
\[
 \sigma_{m-1;j}=U(\alpha+z),\quad \sigma_{m-1;h}=U(\beta+z),\quad
 p/U=\alpha\beta+(\alpha+\beta)z+\omega .
\]
For $z\ge0$, $\sigma_{m-1;j}\ge\alpha U$. For $z=-t<0$, it follows from
$\sigma_{m-1;h}>0$ and $p>0$ that $\beta>t$ and $(\alpha-t)(\beta-t)>\gamma t^2$.
Since $\alpha\ge\beta$, we get $\alpha-t>\sqrt\gamma\,t$.
Hence $\sigma_{m-1;j}\ge c_{N,m}\alpha U$ in either case. This proves
\eqref{eq:appair} since $\eta_{hj}=\delta_h^2U/\sigma_{m-1;j}$.
The convergence of $q_B$ now follows from (1).

Finally, for any pair $\alpha\ge\beta>0$, if $z\ge-\beta/2$, we have
$1\le \sigma_{m-1;j}/\sigma_{m-1;h}\le 2\alpha/\beta$. Otherwise
$(\alpha-t)(\beta-t)>\gamma\beta^2/4$ gives
$\sigma_{m-1;j}/\sigma_{m-1;h}\le4\alpha^2/(\gamma\beta^2)$. This proves the last assertion.
\end{proof}

We now turn to the limiting equation. By \eqref{eq:limitcone},
the blocks $(L,z,c)$ belong to $\mathcal C_r$ if and only if
\[
 c\ge0,\qquad L+z\xi^t+\xi z^t+c\xi\xi^t\in\clGa r
                  \quad\text{for all }\xi\in\R^N .
\]
Indeed, for $c>0$ we complete the square and for $c=0$ we take traces.
In particular, $\mathcal C_r$ is a closed convex cone.

\begin{lemma}\label{lem:rigid}
Suppose $1\le r\le N$, $K\in\Ga r$ and $A$ is symmetric. Put
$q(x)=x^tKx/2$, $f_0(x)=x^tAx/2$ for $x\in\R^N$.
Suppose $U$ is $\mathcal C_r$-harmonic in $\{t>q(x)\}$ and
$U(x,q(x))=f_0(x)$. Assume $U$ is $C^1$ up to the boundary, belongs to $W^{2,p}_{\rm loc}$
in the interior for all finite $p$, and satisfies almost everywhere
\begin{equation}\label{eq:apgrowth}
 0\le U_{tt}\le C_0,\qquad
 \Delta_xU(x,q(x)+s)\le C_R(1+s)\quad (|x|\le R,\ s>0).
\end{equation}

Then $U(x,t)=f_0(x)+a(t-q(x))$, where $a=U_t(0,0)$.
\end{lemma}

\begin{proof}
We first prove that $\lim_{t\to\infty}U_t(x,t)$ is independent of $x$. At points of twice differentiability, taking
quadratic upper test functions gives $D^2U\in\mathcal C_r$.
Twice differentiability follows at $L^p$-Lebesgue points of
$D^2U$ by applying Morrey's inequality to $DU$ minus its affine
approximation, with $p>N+1$. Thus $|D_xU_t|^2\le U_{tt}\Delta_xU$
almost everywhere. By \eqref{eq:apgrowth}, $z(x,s)=U_t(x,q(x)+s)$
is locally Lipschitz up to $s=0$ and satisfies
\[
 |D_x z|^2\le C_R(1+s)z_s=C_Rz_\eta,\qquad \eta=\log(1+s),\quad |x|\le R .
\]
For $x,y\in B_R$ and $0\le S<T$, integrating along the line segment
from $(x,\log(1+S))$ to $(y,\log(1+T))$ and completing the square,
we obtain
\begin{equation}\label{eq:apheight}
 z(y,T)\ge z(x,S)-
 \frac{C_R|x-y|^2}{4\log((1+T)/(1+S))}.
\end{equation}
Here we can mollify in the interior since $|D_xz|^2\le C_Rz_\eta$
is preserved. For $S=0$ use continuity. Letting first $T$ and then $S$ tend to
infinity and interchanging $x,y$, we see that $z(x,s)$ increases to
a common limit $a$, possibly infinite.

For any $\lambda<a$, let
\begin{equation}\label{eq:apminimizer}
 p_\lambda(x)=\min_{t\ge q(x)}(U(x,t)-\lambda t),\qquad
 Q_\lambda=f_0-\lambda q,\qquad v_\lambda=Q_\lambda-p_\lambda .
\end{equation}
On compact $x$-sets, monotonicity, continuity and a finite covering
give a common $T>q(x)$ with $U_t(x,T)>\lambda$. Hence the minimum is attained below $T$ and
$p_\lambda$ is continuous. We show that $p_\lambda$ is $r$-convex. For $\epsilon>0$ small
replace $U-\lambda t$ by $U-\lambda t+\epsilon/(t-q)$.
Over each fixed closed ball in $x$ the minimizers lie strictly
between $q+\delta$ and $T$ for some $\delta=\delta(\epsilon)>0$.
Mollify $U$ in a neighborhood of this closed strip and minimize there. The Hessian of the resulting
function still belongs to $\mathcal C_r$, since this cone is convex
and
\[
 D^2(t-q)^{-1}\geq (t-q)^{-2}\diag(K,0).
\]
The last diagonal entry is positive. Differentiating at the unique
minimum in $t$, we see that the Hessian of the minimum is the Schur
complement of this entry, hence belongs to $\clGa r$. Letting the
mollification radius and then $\epsilon$ tend to zero gives $p_\lambda$
locally uniformly, by compactness and monotone convergence to a
continuous limit. This proves the assertion.

Since $p_\lambda\le Q_\lambda$, the function
$p_\lambda-Q_\lambda-\epsilon|x|^2$ attains its maximum. At this point we thus have
$A-\lambda K+2\epsilon I\in\clGa r$. Letting $\epsilon\downarrow0$
and taking traces gives $\lambda\le\tr A/\tr K$. Thus $a$ is finite
and, since $K\in\Ga r$,
\begin{equation}\label{eq:apmargin}
 A-aK\in\clGa r,\qquad A-\lambda K\in\Ga r\quad(\lambda<a).
\end{equation}

We claim that no lower test $\phi$ for $p_\lambda$ in $\{v_\lambda>0\}$
can satisfy $D^2\phi\in\Ga r$. Otherwise,
subtracting a small quadratic polynomial, we may assume the contact
is strict and $D^2\phi\in\Ga r$ on a closed ball about this point
contained in $\{v_\lambda>0\}$. Over the ball, for $q(x)\le t\le T$
with $T$ as above, $U-\lambda t-\phi$ is positive on the boundary
and vanishes at an interior point. Thus for $\epsilon>0$ sufficiently
small, $\phi+\lambda t+\epsilon t^2$ touches $U$ from below in the
interior after adding a constant. Its Hessian belongs to the interior
of $\mathcal C_r$, a contradiction.

We next prove the estimate
\begin{equation}\label{eq:minimizer-growth}
 0\le v_\lambda(x)\le C_\lambda(1+|x|^2).
\end{equation}
Fix $R\ge1$ and put $L=1+\sup_{B_{2R}}|Q_\lambda|$. Let $h$ be
the smooth admissible solution of $S_r[D^2h]=1$ in $B_{2R}$
with smooth boundary values between $p_\lambda-2L-1$ and
$p_\lambda-2L$ (see \cite[Theorem 3.4]{Wang}). By subharmonicity
$h\le-L<Q_\lambda$. Thus
\[
 p_\lambda+|x|^2-4R^2-2L-1\le h\le p_\lambda\quad\text{in }B_{2R}.
\]
Indeed, failure of the first inequality gives an interior upper test
for $p_\lambda$ with $D^2h-2I\in\clGa r$, contrary to $S_r[D^2h]=1$.
Failure of the second gives a lower test with Hessian $D^2h\in\Ga r$
in $\{v_\lambda>0\}$, contrary to the claim. By Wang's Harnack
inequality \cite[Theorem 4.2]{Wang},
\[
 \sup_{B_R}(-p_\lambda)\le\sup_{B_R}(-h)
 \le C(-h(0))\le C_\lambda(1+R^2).
\]
This proves \eqref{eq:minimizer-growth}.

Finally, we show that $v_\lambda\equiv0$ for each $\lambda<a$.
Let $\lambda_1<\lambda_2<a$ and use subscripts $i$ for $\lambda_i$.
By \eqref{eq:apminimizer},
$0\le v_1\le v_2$. Suppose $v_1\not\equiv0$. Let
$\theta=\sup_{\{v_2>0\}}v_1/v_2\in(0,1]$. For small $\epsilon>0$,
put $b=\theta-\epsilon$ and choose $y$ such that $v_1(y)>bv_2(y)>0$.
By \eqref{eq:minimizer-growth} with constant $C_2$ for $v_2$, we have
\[
 v_1-bv_2-2C_2\epsilon|x-y|^2
 \le C_2\epsilon(1+|x|^2-2|x-y|^2).
\]
Thus the left hand side attains a positive maximum
in $\{v_1>0\}$. At this point $bp_2+Q_1-bQ_2-2C_2\epsilon|x-y|^2$
touches $p_1$ from below after adding a constant. By \eqref{eq:apmargin}
the Hessian of its quadratic part is
\[
 (1-b)(A-\lambda_2K)+(\lambda_2-\lambda_1)K-4C_2\epsilon I\in\Ga r .
\]
Subtracting a small quadratic centered at the maximum point, we
make the contact strict while preserving this inclusion. Since the
mollifications of $p_2$ are $r$-convex and converge locally uniformly
to $p_2$, replacing $p_2$ by these mollifications and adding constants
gives smooth lower test functions for $p_1$ at nearby points of
$\{v_1>0\}$ with Hessians in $\Ga r$. This contradicts our claim.

Consequently $v_\lambda\equiv0$ and $U\ge f_0+\lambda(t-q)$ for
$\lambda<a$. Letting $\lambda\uparrow a$ and integrating $U_t\le a$
in $t$ gives the equality. Clearly $a=U_t(0,0)$.
\end{proof}

\textbf{Declaration on the use of AI tools.}
The authors used GPT to assist in developing and checking mathematical arguments and in preparing the manuscript. 
The authors take full responsibility for the content of this paper.

\enlargethispage{2\baselineskip}

\end{document}